\documentclass
[
    a4paper,
    DIV=11,
    11pt,
    abstracton
]
{scrartcl}

\usepackage{fullpage,authblk,amsmath,amssymb,amsthm, mathtools}
    \usepackage{bm,bbm}
\usepackage{enumerate,paralist}
\usepackage{graphicx}
\usepackage[table]{xcolor}
\usepackage{tikz}
\usetikzlibrary{cd} 
\usetikzlibrary{arrows,decorations.pathmorphing,backgrounds,fit,positioning,shapes.symbols,chains}
\usetikzlibrary{arrows.meta} 
\usepackage{pgfplots}
\usepackage{multirow}
\usepackage[bf, format=plain]{caption} 
\usepackage{subcaption}
\usepackage{dsfont}
\usepackage{stackengine} 
\usepgfplotslibrary{fillbetween}
\usepackage{comment}

\usepackage[pdffitwindow=false,
            plainpages=false,
            pdfpagelabels=true,
            pdfpagemode=UseOutlines,
            pdfpagelayout=SinglePage,
            bookmarks=false,
            colorlinks=true,
            hyperfootnotes=false,
            linkcolor=blue,
            urlcolor=blue!30!black,
            citecolor=green!50!black]{hyperref}
\usepackage{cleveref} 

\graphicspath{{graphics/}}

\title{From correlations to spectral measures: sharp Wasserstein bounds on the circle}

\author[1]{Julia Slipantschuk}
\author[2]{April Herwig}
\author[3]{Oliver Junge}
\author[1]{P\'eter Koltai}

\affil[1]{Universit\"at Bayreuth}
\affil[2]{University of Cambridge}
\affil[3]{Technische Universit\"at M\"unchen}
\date{}

\theoremstyle{plain}
\newtheorem{theorem}{Theorem}[section]
\newtheorem{prop}[theorem]{Proposition}
\newtheorem{main}{Main Result}
\newtheorem{lemma}[theorem]{Lemma}
\newtheorem{cor}[theorem]{Corollary}

\theoremstyle{definition}

\newtheorem{defn}[theorem]{Definition}

\newtheorem{remark}[theorem]{Remark}

\crefname{prop}{Proposition}{Propositions}
\Crefname{prop}{Proposition}{Propositions}
\crefname{cor}{Corollary}{Corollaries}
\Crefname{cor}{Corollary}{Corollaries}
\crefname{defn}{Definition}{Definitions}
\Crefname{defn}{Definition}{Definitions}
\crefname{main}{Main Result}{Main Results}
\Crefname{main}{Main Result}{Main Results}
\crefname{notation}{Notation}{Notations}
\Crefname{notation}{Notation}{Notations}
\crefname{theorem}{Theorem}{Theorems}
\Crefname{theorem}{Theorem}{Theorems}

\newcommand{\N}{\mathbb{N}}
\newcommand{\Q}{\mathbb{Q}}
\newcommand{\Z}{\mathbb{Z}}
\newcommand{\R}{\mathbb{R}}
\newcommand{\C}{\mathbb{C}}
\newcommand{\T}{\mathbb{T}}
\newcommand{\X}{\set{X}}
\newcommand{\lip}{\operatorname{Lip}_1}

\newcommand{\K}{\mathcal{K}}
\newcommand{\U}{\mathcal{U}}

\newcommand{\momf}{\widehat{\mu}_{{f}}}
\newcommand{\ep}{\varepsilon}
\newcommand{\set}[1]{\mathbb{#1}}
\newcommand{\inpr}[2]{\left\langle #1,#2 \right\rangle}

\newcommand{\tor}{\mathbb{T}_{\C}}
\newcommand{\PP}{\mathcal{P}}
\newcommand{\MM}{\mathcal{M}}

\begin{document}

\maketitle

\begin{abstract}
The operator-theoretic view on dynamical systems connects autocorrelations with spectral measures: the former are Fourier coefficients of the latter.
Motivated by the question of how perturbations propagate between these two, 
we quantify how close two measures must be in Wasserstein distance $W_1$ when their Fourier coefficients 
are close in a weighted uniform distance.
For probability measures $\mu, \nu$ on the circle, we prove bounds $\smash{d_*\le W_1\le C\, d_*^{2/3} }$, where $d_*=\sup_{k\ne0}|\widehat\mu(k)-\widehat\nu(k)|/|k|$, and establish optimality of the exponent using Rudin--Shapiro polynomials.
For arbitrary admissible weights, we show that no weighted uniform Fourier distance is bilipschitz equivalent to $W_1$ or recovers it by reparameterization. For measure-preserving bijections, we characterize weak convergence through Wasserstein convergence of their spectral measures.
In the case of circle rotations, we derive quantitative bounds on Wasserstein distances between spectral measures and differences of individual autocorrelations using discrepancy theory, highlighting the role of regularity of the observable function.
\end{abstract}

\section{Introduction}

Since their introduction by Koopman and von Neumann~\cite{koopman1931hamiltonian,koopman1932dynamical}, operator methods have been widely and successfully used to describe and analyze dynamical phenomena. Pioneering work~\cite{halmos1956lectures,davies1982metastable1,davies1982metastable2,lasota2013chaos,boyarsky2012laws} has been extended, theoretically and numerically, and applied in different fields~\cite{dellnitz1999approximation,mauroy2012use,froyland2013analytic,schutte2013metastability}. 
The general appeal of representing the action of nonlinear dynamical systems by infinite-dimensional linear operators lies in the fact that the latter are rather well understood from both theoretical and numerical perspectives. Indeed, the main tool in the majority of studies is the spectral analysis of the operator, once dynamical properties of interest are connected to spectral objects.

For measure-preserving essential bijections $T$ on a probability space $(\X,\mathfrak{A},m)$, the associated Koopman operator $\K \colon L^2(\X,m) \to L^2(\X,m)$, evolving observables $f$ as $\K f = f \circ T$, is unitary. Hence, its spectrum is contained in the unit complex circle $\tor = \{ z\in\C \mid |z|=1\}$ and $\K$ has no residual spectrum. Its action for any $f \in L^2(\X,m)$ can be described by a finite positive measure $\mu_f$ on $[0,2\pi)$ as
\begin{equation}
\label{eq:intro_specmeasdef}
\inpr{\phi(\K) f}{f} = \int_0^{2\pi} \phi(e^{i\theta}) \,d\mu_f(\theta), \quad \text{for all }\phi \in C(\tor),
\end{equation}
where $\theta \in [0,2\pi)$ parametrizes~$\tor$ by~$z = e^{i\theta}$; see~\cite[Chapter~18]{EFHN15}. If $f$ is an eigenvector of $\K$ associated with the eigenvalue $e^{i\theta_*} \in \tor$, then $\mu_f = \|f\|^2\, \delta_{\theta_*}$ is a scaled Dirac measure. It indicates that the observable is evolved (quasi)periodically under~$\K$, depending on whether $\theta_*$ and $2\pi$ are rationally (in)dependent. Less regular is the behaviour of an observable $f$ under iteration with $\K$ whenever $\mu_f$ has a nonzero continuous part. In fact, if $T$ is weakly mixing, the centred correlations $\inpr{\K^k f}{f} - |\int_\X f\,dm|^2$ vanish in the Ces{\`a}ro mean in absolute value~\cite[Theorem~1.23]{Wal00} as~$k\to\infty$. However, every $e^{i\theta}$ in the spectrum of $\K$ is an approximate eigenvalue~\cite[Lemma~1.9, Proposition~1.10]{engel2006short}: For every $\ep>0$, there is an $f_{\ep} \in L^2(\X,m)$ with $\|f_{\ep}\|=1$, such that $\| \K f_{\ep} - e^{i\theta} f_{\ep}\| < \ep$. Consequently, for every such $e^{i\theta}$ there are observables that behave close to quasiperiodically on arbitrarily long time scales, and one expects this to manifest in the spectral measures as 
$\mu_{f_\ep} \approx \delta_{\theta}$ for an appropriate notion of approximation.

Therefore, numerically approximating (mainly the continuous part of) the spectral measure of $\K$ has been investigated intensively in recent literature~\cite{korda2020data,colbrook2021rigorous, colbrook2023mpedmd,giannakis2024consistent}. If $\smash{\mu^n_f}$ is such an approximation, setting $\phi(z) = z^k$ in~\eqref{eq:intro_specmeasdef} shows that the error in the forecasted correlations $\inpr{\K^kf}{f}$ will be governed by some appropriate distance of $\mu_f$ and~$\smash{\mu^n_f}$.
Conversely, one could also ask how errors in the $\smash{\inpr{\K^kf}{f}}$, $k\in\Z$, propagate into~$\mu_f$; see also~\cite{karlsson2013uncertainty}. 
This is interesting for at least two reasons. Firstly, for some other system with Koopman operator $\smash{\widetilde{\K}}$ one could have access to the differences~$\langle\widetilde{\K}^kf,f\rangle-\inpr{\K^kf}{f}$ and the distance between $\widetilde{\mu}_f$ and~$\mu_f$ is sought. 
Secondly, all mentioned works on spectral measure approximation rely in one way or the other on the correlations~$\smash{\inpr{\K^kf}{f}}$. Since dynamical information is mostly available in the form of trajectories $x_0, x_1, \ldots, x_N$, where $x_{t+1} = Tx_t$, these can be leveraged to estimate correlations. 
If $T$ is ergodic, Birkhoff's ergodic theorem
applied to $(f\circ T^k)\,\overline{f}\in L^1(\X,m)$ gives for $m$-almost every initial point $x_0$
and every $k\ge0$ that
$\inpr{\K^k f}{f} = \lim_{N\to\infty}\frac{1}{N-k+1} \sum_{t=0}^{N-k} f(x_{t+k}) \overline{f(x_t)}$
(and $\smash{\inpr{\K^{-k} f}{f} = \overline{\inpr{\K^k f}{f}}}$).
Again, the question of sensitivity of the spectral measure with respect to these correlations arises.\footnote{In some contexts it is more common to consider cross-correlation instead of autocorrelation. Since the former is recovered from the latter by polarization,
$\inpr{\K^k f}{g} = \frac14 \sum_{j=0}^{3} i^j \inpr{\K^k (f+i^j g)}{f+i^j g}$, 
throughout this work we restrict our attention to autocorrelations and their spectral measures~$\mu_f$.}

The present work is thus concerned with the question of how error propagates between the correlations $\inpr{\K^k f}{f}$ and the associated spectral measure. By noting from~\eqref{eq:intro_specmeasdef} that 
\[
\momf(-k) = \int_0^{2\pi} e^{ik\theta} \, d\mu_f(\theta) = \inpr{\K^k f}{f},
\]
i.e., that the correlations are the Fourier coefficients of the spectral measure, a qualitative answer to this question can be given by Lévy's continuity theorem~\cite{Levy1937TheorieAddition}. Namely, weak convergence of $\mu^n_f$ to $\mu_f$ is equivalent to pointwise convergence of all Fourier coefficients: $\momf^n(k) \to \momf(k)$ as~$n\to\infty$. Note, on the one hand, weak convergence of probability measures on compact spaces is metrized by the Wasserstein-1 distance. This property makes this distance a natural tool to compare probability measures.
On the other hand, a result going back to Halmos gives that convergence $\inpr{\K_n^k f}{g} \to \inpr{\K^k f}{g}$ for all $f,g \in L^2(\X, m)$ is equivalent to weak convergence of the associated measure-preserving transformations~\cite[p.~62]{halmos1956lectures}. This observation readily proves \Cref{cor:weak_characterization}, which states that $T_n$ converges weakly to $T$ if and only if $\mu^n_f$ converges to $\mu_f$ in the Wasserstein-1 distance for every~$\smash{ f\in L^2(\X,m) }$.

In the remainder of this work we are going to be concerned with quantitative versions of this observation. More precisely, we will derive quantitative relationships between the differences $\inpr{\K_n^k f}{f} - \inpr{\K^k f}{f}$, $k\in\Z$, and the Wasserstein-1 distance $W_1$ of $\mu^n_f$ and~$\mu_f$.
Some of these can (and will) be formulated in a framework independent of dynamical systems, and thus are potentially of independent interest.
Our contributions are the following.
\begin{enumerate}[(a)]
    \item We consider a class of \emph{Fourier-based distances} for probability measures, 
    defined as
    \[
        d_\omega(\mu,\nu) = \sup_{k\neq 0} \frac{|\widehat\mu(k)-\widehat\nu(k)|}{\omega_{|k|}},
    \]
    for some fixed $\omega = (\omega_k)_{k \in \N} \subset (0, \infty)$ with $\inf_k \omega_k > 0$.
    Denoting $d_* = d_\omega$ with $\omega = (k)_{k \in \N}$ (a special case of the so-called \emph{Toscani distance}~\cite{gabetta1995metrics}), we show that for probability measures on $\T = \R/(2\pi\Z)$ one has
    \[
    d_*(\mu,\nu) \le W_1(\mu,\nu) \le C\,d_*(\mu,\nu)^{2/3},
    \]
    where both the constant 1 in the first inequality and the exponent $2/3$ in the second inequality cannot be improved. We control the $W_1$ distance by the distance of Fourier coefficients using recent results~\cite{BobkovLedoux2021AKT,borda2025smoothing}, and use Rudin--Shapiro polynomials~\cite{Shapiro,Rudin} to show that no sharper control is possible.
    The techniques bear similarities with those from number theory concerned with the Erd{\H o}s--Tur{\'a}n inequality~\cite{niederreiter1973berry,ruzsa1994inequality}.
    These statements comprise \Cref{prop:autocorr_conv_quant,prop:equiv_W1_d1,thm:lowerW1bound}, 
    summarized as \cref{main1}.

    \item Extending the previous point, we characterize the mismatch between the two metrics:
    \begin{enumerate}
        \item[(i)] there exists no $\omega$ such that the metrics $W_1$ and $d_\omega$ are  bilipschitz equivalent;
        \item[(ii)] there exist no $\omega$ and $h \colon \R \to \R$ such that $W_1 = h \circ d_\omega$;
        \item[(iii)] there exists no $\omega$ such that (small) metric balls for $W_1$ are also metric balls for $d_\omega$; more generally, for small $\ep > 0$ there exists no $\xi_\ep\colon \Z\setminus\{0\}\to(0,\infty)$ such that
        \[
        |\widehat \mu(k) - \widehat \nu(k)| < \xi_\ep(k), ~ \forall k \neq 0 
        \quad \iff \quad W_1(\mu,\nu) < \ep \qquad \text{ for all } \mu,\nu\in\PP(\T).
        \]
    \end{enumerate}

    We also establish that the exponent $2/3$ relating $W_1$ to pointwise Fourier conditions is intrinsic: 
    defining $E_\ep(k)$ to be the tightest necessary bound on $|\widehat \mu(k) - \widehat \nu(k)|$ given $W_1(\mu,\nu) \leq \ep$,
    and $\Psi(\ep)$ the largest $W_1$ distance of two measures $\mu, \nu$ 
    with $| \widehat \mu(k) - \widehat \nu(k)| \leq E_\ep(k)$ for all $k \neq 0$, 
    we show that $\Psi(\ep) \sim \ep^{2/3}$, for small $\ep > 0$.
    These results comprise \Cref{cor:no-equivalence,cor:no-reparam,prop:no-pointwise,thm:gap}, summarized in \cref{main2}.
    
    \item With the aid of discrepancy theory we construct explicit examples of dynamical systems $T,T_n$ and observables $f$ for which the proximity $W_1(\mu_f^n,\mu_f)$ of spectral measures and the differences $\smash{ \inpr{\K_n^k f}{f} - \inpr{\K^k f}{f} }$ are on a different order of some vanishing parameter~$\ep_n$. This is the content of \Cref{thm:W1_eps_s,thm:coeff_eps_rate}. In \Cref{ssec:realizing the gap} we show that the extreme case $W_1 \sim d_*^{2/3}$ from (a) can be realized by spectral measures of dynamical systems.
\end{enumerate}

This work is structured as follows. 
We state our results precisely in \Cref{ssec:main_results}, after having collected the preliminaries necessary to formulate and develop these results in \Cref{sec:prelim}.
In \Cref{sec:Wassertein_vs_Fourier}, we explore connections between the Wasserstein-1 and Fourier-based distances of general probability measures on the circle.
\Cref{sec:circle_rotation} considers how these connections can be specified for spectral measures of circle rotations.

\section{Preliminaries}
\label{sec:prelim}

Let $(\set{K},d)$ be a complete separable metric space. We write $\MM(\set{K})$ for the space of finite real signed Borel measures on $\set{K}$ having bounded support, $\MM_0(\set{K}) \subset \MM(\set{K})$ for the subspace of measures with total mass zero, and $\PP(\set{K}) \subset \MM(\set{K})$ for the set of probability measures.

\subsection{The $W_1$ metric}

We denote by $\lip(\set{K}) = \{\varphi\colon \set{K} \to \R : |\varphi(x)-\varphi(y)| \leq d(x,y), x, y \in \set{K}\}$ the class of Lipschitz functions with Lipschitz constant~$1$. The $W_1$ metric (or 1-Wasserstein / Kantorovich--Rubinstein metric, \cite{KantorovichRubinstein1958}) on $\PP(\set{K})$ is defined as 
\begin{equation}
\label{eq:W1Kantorovich}
    W_1(\mu, \nu) = \sup \left\{\int_{\set{K}} \varphi\; d\left(\mu - \nu\right) \colon \varphi \in \lip(\set{K})\right\}.
\end{equation}
The corresponding Kantorovich--Rubinstein norm on $\MM_0(\set{K})$ is denoted $\|\sigma\|_{W_1} = \sup \{ \int_{\set{K}}\varphi\,d\sigma : \varphi\in\lip(\set{K})\}$, so that $W_1(\mu,\nu)=\|\mu-\nu\|_{W_1}$. 

If $\set{K}$ is compact then $W_1$ metrizes the weak-* topology\footnote{$\mu_n \to \mu$ if $\int_{\set{K}} f d\mu_n \to \int_{\set{K}} f d\mu$ for any continuous bounded function $f$ on~$\set{K}$.} on $\PP(\set{K})$~\cite{Villani2009OptimalTransport}.
Since this distance is homogeneous with respect to scaling of the involved measures, it is a well-defined metric for finite measures that are ``balanced'', i.e., which satisfy~$\mu(\set{K}) = \nu(\set{K})$. Since~\eqref{eq:W1Kantorovich} only depends on the difference $\mu-\nu$, which is a signed measure, the $W_1$ distance is also a metric for finite, balanced, \emph{signed} measures. In particular, for finite positive measures $\mu,\nu$ with $\mu(\set{K}) = \nu(\set{K}) = t > 0$,
we have $W_1(\mu,\nu) = t\, W_1(\mu/t, \nu/t)$, where $\mu/t, \nu/t \in \PP(\set{K})$.

We will be interested in probability measures on~$\set{K} = \T = \R/(2\pi\Z)$, which parametrizes~$\tor$. 
The Fourier coefficients of a measure $\mu \in \MM(\T)$ are given by 
$\widehat{\mu}(k) = \int_{\T} e^{-ik\theta}\,d\mu(\theta)$ for~$k\in\Z$.
There are various bounds on the $W_1$ distance of probability measures in terms of their Fourier coefficients~\cite{Bobkov2016Proximity,BobkovLedoux2021AKT,borda2021equidistribution,Borda2021BerryEsseen,borda2025smoothing}. 
The sharpest currently available bounds we are aware of are the following; both contained in \cite[Theorems~1 and~2]{borda2025smoothing}.
One bound is \cite[Proposition~3]{borda2021equidistribution}, stating (after rescaling from $[0,1)$ to $[0,2\pi)$) that there is a constant $c>0$ such that for $\mu,\nu \in \PP(\T)$ and every integer $K\ge 1$, 
\begin{equation}
    \label{eq:Borda_bound}
    W_1(\mu,\nu) \le \frac{c}{K} + c\left( \sum_{0<|k|<K} \frac{|\widehat{\mu}(k) - \widehat{\nu}(k)|^2}{k^2} \right)^{1/2}.
\end{equation}
Another bound is \cite[Proposition~2]{BobkovLedoux2021AKT}, which states that for any $t>0$ one has
\begin{equation}
    \label{eq:Bobkov_bound}
    W_1(\mu,\nu) \le \bigg( \sum_{k\neq 0} \frac{1}{k^2} e^{-2k^2 t} \left|\widehat{\mu}(k) - \widehat{\nu}(k) \right|^2 \bigg)^{1/2} + 2\sqrt{2t}.
\end{equation}
Below we shall use the bound \eqref{eq:Borda_bound}, as it is somewhat simpler to handle in our computations, noting that using the bound \eqref{eq:Bobkov_bound} gives essentially the same results.

\subsection{Fourier-based metrics}
\label{ssec:fourier-metrics}

In \cite{auricchio2020equivalence} (see also \cite{gabetta1995metrics}), the authors studied a metric for probability measures of the form 
$d(\mu,\nu) = \sup_{k \neq 0} |\widehat\mu(k)-\widehat\nu(k)| / |k|^s$. 
This metric is also known as the \emph{Toscani distance}.
On $\PP(\T)$ and for $s>0$, it metrizes
weak convergence just like $W_1$ (see \Cref{rem:weak_topology} below).

Here, restricting our attention to probability measures on $\T$, we generalize 
the notion slightly. Let the space of positive real sequences bounded away from zero be denoted
$$\Omega = \{ \omega = (\omega_k)_{k \in \N} \subset (0, \infty) :  \inf_k \omega_k > 0 \}.$$
For $\omega \in \Omega$, 
we define a \emph{Fourier-based distance} on $\PP(\T)$ by\footnote{Using symmetric weights $\omega_{|k|}$, $k \in \Z\setminus\{0\}$,
is a natural choice, since $\widehat\mu(-k) = \overline{\widehat\mu(k)}$ for every real measure $\mu$.}
\[
    d_\omega(\mu,\nu) = \sup_{k\neq 0} \frac{|\widehat\mu(k)-\widehat\nu(k)|}{\omega_{|k|}}.
\]
The condition $\inf_k \omega_k > 0$ guarantees that $d_\omega(\mu,\nu) < \infty$ on $\PP(\T)$.
Further, for $\sigma\in\MM_0(\T)$ a signed measure of total mass zero, 
let $\|\sigma\|_\omega = \sup_{k\neq 0}|\widehat\sigma(k)|/\omega_{|k|}$, which defines a norm on $\MM_0(\T)$, such that $d_\omega(\mu,\nu) = \|\mu-\nu\|_\omega$ for $\mu,\nu\in\PP(\T)$. For convenience, we will write $d_* = d_\omega$ for the special case of $\omega = (k)_{k \in \N}$, which corresponds to the standard Toscani distance.

For a measure space $(Y,\nu)$ we denote by $L^p(Y,\nu)$, $p=1,2,\infty$, the space of complex-valued
$p$-integrable functions on~$Y$ (essentially bounded for $p = \infty$) with associated norm $\|\cdot\|_p$, and by $L^p(Y;\R,\nu)$ the respective subspace of real-valued functions.

We now show that any Fourier-based distance is an integral probability metric like $W_1$.
For this, let $\lambda$ denote the normalized Lebesgue measure on $\T$. We define the Fourier
coefficients of a function $\phi \in L^1(\T,\lambda)$ as those of the measure $\phi\,\lambda$, i.e.,
$\smash{ \widehat\phi(k) } = \int_\T \phi\, e^{-ik\theta}\,d\lambda(\theta)
= \smash{ \frac{1}{2\pi}\int_0^{2\pi} \phi(\theta)\, e^{-ik\theta}\,d\theta }$, so that
$\smash{ \phi = \sum_{k\in\Z} \widehat\phi(k) e^{ik\theta} }$ whenever the series converges absolutely.

\begin{prop}
\label{prop:Toscani_IPM}
Fix $\omega \in \Omega$, and let
$$\mathcal F_\omega = \left\{\phi\in L^2(\T;\R, \lambda): \widehat\phi(0)=0, \sum_{k\neq 0} \omega_{|k|}\,|\widehat\phi(k)| \le 1\right\}.$$ 
Then, for every $\sigma\in\MM_0(\T)$,
\[
\|\sigma\|_\omega = \sup_{\phi\in\mathcal F_\omega}\left|\int_{\T}\phi\,d\sigma\right|.
\]
\end{prop}

\begin{proof}
Since $\inf_k \omega_k > 0$, every $\phi\in\mathcal F_\omega$ has an absolutely convergent Fourier
series, so its $L^2$-equivalence class contains a unique continuous representative
$\phi = \sum_{k} \widehat\phi(k) e^{ik\theta}$ (with uniformly converging series). 
Hence the integral $\int_\T \phi \, d\sigma$ is well-defined for any $\sigma \in \MM_0(\T)$. Further, using the H\"older inequality in the third step, 
\[
\left|\int_{\T}\phi\,d\sigma\right|
= \left|\sum_{k\neq 0}\widehat\phi(-k)\,\widehat\sigma(k)\right|
= \left|\sum_{k\neq 0}\widehat\phi(-k)\omega_{|k|}\frac{\widehat\sigma(k)}{\omega_{|k|}}\right|
\le \sup_{k\neq 0}\frac{|\widehat\sigma(k)|}{\omega_{|k|}}  \sum_{k\neq 0}\omega_{|k|}\,|\widehat\phi(k)| 
\le \|\sigma\|_\omega.
\]

Conversely, similarly to~\cite[Proposition~2]{mariucci2018wasserstein}, fix $k\neq 0$ and choose $\beta_k\in \T$ such that $e^{i\beta_k} \widehat{\sigma}(k) = \left|\widehat{\sigma}(k)\right|$. 
The function $\varphi_k(\theta)=\operatorname{Re}(e^{i\beta_k}e^{-ik\theta})/\omega_{|k|}$ is real-valued, and its only nonzero Fourier coefficients are
$\widehat\varphi_k(\mp k) = e^{\pm i\beta_k}/(2\omega_{|k|})$, so that
$\sum_{j\neq0}\omega_{|j|}|\widehat\varphi_k(j)| = 1$ and $\varphi_k\in\mathcal F_\omega$.
Since $\sigma$ is real, $\int_\T\varphi_k\,d\sigma = \operatorname{Re}\big(e^{i\beta_k}\widehat\sigma(k)\big)/\omega_{|k|} = |\widehat\sigma(k)|/\omega_{|k|}$, and hence
\[
\sup_{\phi\in\mathcal F_\omega}\left|\int_{\T}\phi\,d\sigma\right|
\ge \left|\int_{\T}\varphi_k\,d\sigma\right|
= \frac{|\widehat\sigma(k)|}{\omega_{|k|}}.
\]
Thus $\sup_{\phi\in\mathcal F_\omega}\left|\int_{\T}\phi\,d\sigma\right|\ge \sup_{j\neq 0}|\widehat\sigma(j)| / \omega_{|j|} = \|\sigma\|_\omega$.
\end{proof}

\begin{remark}
\label{rem:dstar_leq_W1}
In the special case of $\mathcal{F}_* = \mathcal{F}_\omega$ with $\omega = (k)_{k \in \N}$, 
we observe that $\mathcal{F}_* \subset C^1(\T)$. 
Moreover, for $\phi \in \mathcal{F}_*$ we have $|\phi'(\theta)| \le \sum_{k\neq 0} |i k| \big|\widehat{\phi}(k)\big| \le 1$ for every $\theta \in \T$, and hence also 
$\mathcal{F}_* \subset \lip(\T)$. This implies $d_*(\mu,\nu) \le W_1(\mu,\nu)$ by~\eqref{eq:W1Kantorovich} and \Cref{prop:Toscani_IPM}.
\end{remark}

\begin{remark}
\label{rem:weak_topology}
For any $\omega\in\Omega$, convergence in $d_\omega$ and in $W_1$ are equivalent on $\PP(\T)$ if and only
if $\lim_k\omega_k=\infty$.
Indeed, recall that $W_1$ metrizes weak convergence on $\PP(\T)$, and that weak convergence of
probability measures on $\T$ is equivalent to convergence of all Fourier coefficients (Lévy's
continuity theorem~\cite{Levy1937TheorieAddition,Cramer1937RandomVariables}). Let
$\mu_n,\mu\in\PP(\T)$ and write $\Delta_n(k) = \widehat\mu_n(k)-\widehat\mu(k)$.
If $d_\omega(\mu_n,\mu)\to0$, then $|\Delta_n(k)|\le\omega_{|k|}\,d_\omega(\mu_n,\mu)\to0$ for every
$k\neq0$, so $W_1(\mu_n,\mu)\to0$.
Conversely, let $\omega_k\to\infty$ and suppose $\Delta_n(k)\to0$ for every $k$. Given $\delta>0$,
choose $K$ with $2/\inf_{j>K}\omega_j<\delta$. Since $|\Delta_n(k)|\le2$,
\[
d_\omega(\mu_n,\mu)\le\max_{0<|k|\le K}\frac{|\Delta_n(k)|}{\omega_{|k|}}
+\frac{2}{\inf_{j>K}\omega_j},
\]
so $\limsup_n d_\omega(\mu_n,\mu)\le\delta$. As $\delta$ is arbitrary, $d_\omega(\mu_n,\mu)\to0$.
Finally, if $\omega_{k_j}\le B$ along a sequence $k_j\to\infty$, then $\mu_j=\delta_{\pi/k_j}$
satisfies $W_1(\mu_j,\delta_0)=\pi/k_j\to0$, but
$d_\omega(\mu_j,\delta_0)\ge|1-e^{-i\pi}|/\omega_{k_j}\ge2/B$.
\end{remark}

\begin{remark}
    In \cite[Theorem~1]{toscani1999probability} it is shown on $D_{\sigma}$ (mean-zero probability measures on $\R^n$ with fixed finite variance) that convergence in $d_\omega$ is equivalent to weak convergence to a limit that is in $D_{\sigma}$, for the weight function $\omega(\xi) = |\xi|^2$ (note that on the domain $\R^n$ Fourier frequencies $\xi$ are continuous rather than discrete).
    On fixed regular finite grids, \cite[Section~3]{auricchio2020equivalence} establishes comparisons between periodic Fourier-based metrics and Wasserstein distances, with constants depending on the discretization. These metrics and hypotheses differ from the discrete-frequency supremum metric studied here. 
    In~\cite{cao2024equivalence}, an analogous distance to $d_{\omega}$ is compared with $W_1$ and $W_2$ for probability measures on~$\N$.
    The recent preprint~\cite{mohammadi2026toscani} considers $L^p$-integrated Toscani distances and uses them to lower-bound Wasserstein metrics.
\end{remark}

\subsection{Spectral measures of unitary operators}
\label{ssec:spectral_measures}

Consider a Hilbert space~$H$. Spectral measures of unitary operators can be used to describe a ``spectral decomposition'' of a unitary operator $\U: H \to H$.

The spectral theorem for normal matrices on $\C^n$ says that if $U\in \C^{n\times n}$ is unitary, 
there is an orthonormal basis $(v_k)_{k=1}^n$, and eigenpairs $(\lambda_k,v_k)$ of $U$, such that $ U = \sum_{k=1}^n \lambda_k v_k v_k^*$ \cite{HornJohnson2012MatrixAnalysis}. Here, $v_kv_k^*$ is an orthogonal projection onto $\mathrm{span}\{v_k\}$. Note also that $|\lambda_k|=1$ for all $k$ by the unitarity of~$U$, thus $\lambda_k \in \tor$. The spectral theorem for unitary operators generalizes this statement, by replacing the summation over projections from the matrix case by an integral. For self-contained introductions see, e.g., \cite{Conway1990FunctionalAnalysis,Arveson2002SpectralTheory,ReedSimon1980FunctionalAnalysis,Takesaki1979OperatorAlgebrasI,EFHN15,Nad20}. We shall collect the facts relevant for our discussion; see, in particular,~\cite[Chapter~18]{EFHN15}.

For fixed $f \in H$ and a fixed unitary $\U$, the sequence $c_k = \inpr{\U^k f}{f}$, $k\in\Z$,
is positive definite, since by unitarity
$\smash{ \sum_{j,l} z_j \overline{z_l}\, c_{j-l} = \| \sum_j z_j \U^j f \|^2 \ge 0 }$
for all finitely supported $(z_j)_j \subset \C$. By Herglotz' theorem \cite[I.7.6]{katznelson1968} there is a unique
finite positive Borel measure $\mu_f$ on $\T$ -- called the \emph{spectral measure associated
to~$f$} -- such that
\[
\inpr{\U^k f}{f} = \int_0^{2\pi} e^{i k \theta}\, d\mu_f(\theta) \quad \text{for all }k\in\Z,
\]
and $\mu_f(\T) = \|f\|^2$. By the polarization
identity, the measures $\mu_f, f\in H$, determine all correlations
$\inpr{\U^k f}{g}$, $f,g \in H$.

\subsection{MPT convergence}
We consider a probability space $(\X, \mathfrak{A}, m)$ and measure-preserving transformations $T \colon \X \to \X$ on it, i.e., $m = m \circ T^{-1}$ (see e.g., \cite{Petersen1983ErgodicTheory}).
As $T$ is measure-preserving, the associated Koopman operator $\K = \K_T\colon L^2(\X, m) \to L^2(\X,m)$ given by 
\[
\K f = f\circ T
\]
is an isometry, i.e.~$\|\K f\| = \|f\|$ for all $f\in L^2(\X,m)$.
In addition, if $T$ is (essentially) invertible, then $\K$ is unitary. Then, in particular we have $(\K_T)^{-1} = \K_{T^{-1}}$ and its spectrum is contained in the unit circle,
i.e.~$\sigma(\K_T) \subset \tor = \{z \in \C \colon |z| = 1\}$. 
We shall use \emph{mpt} to denote measure-preserving (essential) bijections.
We also refer to the spectral measures of an mpt by meaning the spectral measure of the associated Koopman operator.
We note that $\mu_f(\T) = \|f\|^2$ for every mpt, so that the spectral measures associated with $f$
of any two mpts are positive measures of equal mass, and their $W_1$ distance is well defined.

We say a sequence of mpts $(T_n)_n$ converges weakly to the mpt $T$, denoted by $T_n  \xrightarrow{w} T$, if 
$m(T_n(A) \triangle T(A)) \to 0$ as $n\to \infty$ for any measurable set~$A$.
We have the following simple characterization result, going back at least to Halmos \cite[p.~62]{halmos1956lectures}; see also~\cite[Lemma~18]{KoKu24}.
\begin{lemma}
\label{lem:halmos_weak_conv}
    Let $T_n, T$ be (essentially) invertible mpts, $n\in \N$. Then the following are equivalent. Limits are meant as $n\to \infty$.
    \begin{enumerate}[(a)]
        \item $T_n  \xrightarrow{w} T$.
        \item $T_n^{-1}  \xrightarrow{w} T^{-1}$.
        \item $\K_n \to \K$ in the strong operator topology, i.e., $\|\K_n f - \K f\| \to 0$ for all $f\in L^2(\X,m)$.
        \item $\K_n \to \K$ in the weak operator topology, i.e., $\inpr{ \K_n f - \K f}{g} \to 0$ for all $f,g\in L^2(\X,m)$.
        \item $\|\K_n^k f - \K^k f\| \to 0$ for all $k\in \Z$ and all~$f\in L^2(\X,m)$.
    \end{enumerate}
\end{lemma}

We obtain the following characterizations between mpts,
their Koopman operators, and their spectral measures.

\begin{cor}
    \label{cor:autocorr_conv}
    Let $T_n, T$ be (essentially) invertible mpts, $n\in \N$, and $f\in L^2(\X,m)$. The following are equivalent.
    \begin{enumerate}[(a)]
        \item For all $k\in\Z$ we have $\inpr{\K_n^k f}{f} \to \inpr{\K^k f}{f}$ as $n\to \infty$.
        \item $W_1\big(\mu_f, \mu^n_f\big) \to 0$ as $n\to \infty$.
    \end{enumerate}
\end{cor}

\begin{proof}
    We may assume $f \neq 0$, so $\mu_f/\|f\|^2$ and $\mu_f^n/\|f\|^2$ are probability measures
    whose Fourier coefficients are $\inpr{\K^{-k} f}{f}/\|f\|^2$ and
    $\inpr{\K_n^{-k} f}{f}/\|f\|^2$, respectively. By Lévy's continuity
    theorem~\cite{Levy1937TheorieAddition}, (a) is equivalent to weak convergence of
    $\mu^n_f/\|f\|^2$ to $\mu_f/\|f\|^2$, and since $W_1$ metrizes weak convergence on
    $\PP(\T)$, to $W_1(\mu_f, \mu^n_f)  = \|f\|^2 W_1(\mu_f/\|f\|^2, \mu^n_f/\|f\|^2) \to 0$.
\end{proof}

\begin{cor}
\label{cor:weak_characterization}
    Let $T_n, T$ be (essentially) invertible mpts, $n\in \N$. The following are equivalent.
    \begin{enumerate}[(a)]
        \item $T_n  \xrightarrow{w} T$ as $n\to \infty$.
        \item $W_1(\mu_f, \mu^n_f) \to 0 $ as $n\to\infty$ for all complex-valued $f \in L^2(\X,m)$.
    \end{enumerate}
\end{cor}

\begin{proof}
    (a)$\Rightarrow$(b): By \Cref{lem:halmos_weak_conv}(e),
    $|\inpr{\K_n^k f}{f} - \inpr{\K^k f}{f}| \le \|\K_n^k f - \K^k f\|\,\|f\| \to 0$ for all
    $k\in\Z$ and $f \in L^2(\X,m)$, so \Cref{cor:autocorr_conv} applies.
    (b)$\Rightarrow$(a): By \Cref{cor:autocorr_conv}, $\inpr{\K_n f}{f} \to \inpr{\K f}{f}$
    for all $f$. By the polarization identity, for a linear operator $\mathcal{A}$ we have that $\langle \mathcal{A}f, g\rangle = \frac14\sum_{j=0}^{3} i^j \,\big\langle \mathcal{A}(f+i^j g),\, f+i^j g\big\rangle$, implying $\inpr{\K_n f}{g} \to \inpr{\K f}{g}$ for all $f,g$, which by
    \Cref{lem:halmos_weak_conv}(d) is equivalent to (a).
\end{proof}

We note that the polarization proof step requires complex-valued observables, and in fact \Cref{cor:weak_characterization} does not hold 
if in (b) only real-valued functions $f$ are considered.
Then the correlations $\inpr{\K^k f}{f}$ are real, and $\mu_f$ is the same
for $T$ and $T^{-1}$. For instance, for an irrational rotation $T$, the constant sequence
$T_n = T^{-1}$ satisfies (b) for all real-valued $f$, but not~(a).

\subsection{Main results}
\label{ssec:main_results}

Here we collect our main findings in a compact form.
Summarizing \Cref{prop:equiv_W1_d1}, \Cref{thm:lowerW1bound}, and the discussion at the end of \Cref{ssec:sharper} yields the first main result.
\begin{main}
\label{main1}
    There exists $C>0$ such that for every $\mu,\nu\in\PP(\T)$ one has
    \[
    d_*(\mu,\nu) \le W_1(\mu,\nu) \le C\,d_*(\mu,\nu)^{2/3}.
    \]
In particular, the bounds are optimal in the following sense:
\begin{enumerate}[(a)]
  \item $d_*(\delta_0,\delta_\varepsilon)/W_1(\delta_0,\delta_\varepsilon)
        =2\sin(\varepsilon/2)/\varepsilon\to1$ as $\varepsilon\to0$, so the constant $1$
        cannot be improved;
  \item there exists $c > 0$ such that for every $0 < \varepsilon < \tfrac{1}{8 \sqrt 2}$ there are $\mu,\nu\in\PP(\T)$ with
        $d_*(\mu,\nu)=\varepsilon$ and $W_1(\mu,\nu)\ge c\,\varepsilon^{2/3}$;
        in particular no bound $W_1\le C_\kappa\,d_*^{\kappa}$ with $\kappa > 2/3$ can hold.
\end{enumerate}
\end{main}

\begin{remark}
\label{rem:main1_scaled}
    By homogeneity, \Cref{main1} applies to positive measures of equal mass. In particular,
    for spectral measures $\mu_f, \mu_f'$ of two mpts and $f \neq 0$,
    \[
    d_*(\mu_f,\mu_f') \le W_1(\mu_f,\mu_f') \le C\,\|f\|^{2/3}\, d_*(\mu_f,\mu_f')^{2/3}.
    \]
    Here $d_*$ is defined for positive measures of equal mass with the same formula as on~$\PP(\T)$.
\end{remark}

Our second set of results, consisting of 
\Cref{cor:no-equivalence,prop:no-pointwise,cor:no-reparam,thm:gap},
is that the $W_1$ metric cannot be characterized by a pointwise Fourier condition, 
and that the exponent $2/3$ is intrinsic to their relation.
\begin{main}
\label{main2}
\begin{enumerate}[(a)]
\item There is no $\omega \in \Omega$ such that $W_1$ and $d_\omega$ are bilipschitz equivalent, 
    i.e.~such that $c\,d_\omega \leq W_1 \leq C\,d_\omega$ for some $c, C > 0$ (on $\PP(\T)$).
\item For $\lambda \in \PP(\T)$ the normalized Lebesgue measure and $\ep > 0$ small,
    there is no $\xi_\ep\colon \Z\setminus\{0\} \to (0,\infty)$ 
    such that, for all $\mu \in \PP(\T)$,
    \[
        W_1(\lambda,\mu) < \ep \iff |\widehat\lambda(k) -\widehat\mu(k)| < \xi_\ep(k) \quad \forall k \neq 0;
    \]
    and the same holds if one or both of the inequalities are replaced by non-strict ones.
    In particular, there is no $\omega \in \Omega$ and $r > 0$, such that
    the open or closed $W_1$-ball of radius $\ep$ around $\lambda$ 
    coincides with the open or closed $d_\omega$-ball of radius $r$ around~$\lambda$.

    Moreover, there is no $\omega \in \Omega$ and function $h \colon \R \to \R$ such that $W_1 = h\circ d_\omega$ on~$\PP(\T) \times \PP(\T)$.
\item For $\ep > 0$ and $k\neq 0$, let $E_\ep(k) = \sup\big\{|\widehat\mu(k)-\widehat\nu(k)| : \mu,\nu\in\PP(\T),\ W_1(\mu,\nu)\le\ep\big\}$ be the sharpest pointwise Fourier bound 
of the $\ep$-ball in $W_1$,
and denote the maximal $W_1$ distance under this bound by
\[
\Psi(\ep) = \sup\big\{W_1(\mu,\nu):\mu,\nu\in\PP(\T),\ |\widehat\mu(k)-\widehat\nu(k)|\le E_\ep(k)\ \forall k\neq0\big\}.
\]
Then there exist $c_0, C_0 > 0$ such that $c_0\, \ep^{2/3} \leq \Psi(\ep) \leq C_0\, \ep^{2/3}$, for small $\ep > 0$.
\end{enumerate}
\end{main}

Finally, concrete examples of dynamical systems can be given, where there is a difference between the order of closeness of the spectral measures in the $W_1$ distance and of their Fourier coefficients. 
\Cref{thm:W1_eps_s,thm:coeff_eps_rate} give:
\begin{main}
\label{main3}
    Let $s\in (\frac12,1)$. There exist measure-preserving bijections $T, T_n$ of $\X = [0,1)$ equipped with the Lebesgue measure, $n\in\N$, a real positive sequence $\ep_n\to 0$, and an observable $f \in L^2(\X)$ such that the following statements hold. Thereby, $\mu_f$ and $\mu_f^n$ denote the spectral measures associated with~$f$ for $T$ and $T_n$, respectively.
    \begin{enumerate}[(a)]
        \item
        There are $C_1, C_2 > 0$ such that
        \[
            C_1 \ep_n^s \leq W_1(\mu_f, \mu_f^n) \leq C_2 \ep_n^s \log(1/\ep_n),
        \]
        for all $n \in \N$.
        \item For all $k \in \Z \setminus \{0\}$ there are $c_k, C_k > 0$, such that for all $n$,
        \begin{equation*}
            c_k \ep_n  \leq | \widehat \mu_f(k) - \widehat \mu_f^n (k)| \leq C_k \ep_n.
        \end{equation*}
        \item The upper-bound constant $C_k$ from (b) satisfies
        \begin{equation*}
        C_k \leq A |k|^{3-2s} \qquad \text{for all } k \in \Z \setminus \{0\},
        \end{equation*}
        where $A > 0$ is a constant independent of~$k$.
    \end{enumerate}
\end{main}

\begin{remark}
    We note that by conjugacy, for example as done in \cite[Theorem~23]{KoKu24}, the previous result can be carried over to any \emph{standard nonatomic probability space} (up to measure-space isomorphism modulo null sets).
\end{remark}

\section{On the Wasserstein and Fourier-based distances on $\PP(\T)$}
\label{sec:Wassertein_vs_Fourier}

\subsection{A gap in the asymptotics}

Recall that the Fourier coefficients of a measure $\mu$ on $\T$ are given by $\widehat{\mu}(k) = \int_\T e^{-ik\theta}\,d\mu(\theta)$. Note that the difference of Fourier coefficients of probability measures cannot exceed~2, since each Fourier coefficient is bounded in magnitude by~1.
We have the following bounds.

\begin{prop}
    \label{prop:autocorr_conv_quant}
    Let $\mu,\nu \in \PP(\T)$. Then the following statements hold.
    \begin{enumerate}[(a)]
        \item If $W_1(\mu, \nu) \le \ep$ for some $\ep > 0$, then 
        \[
        \left| \widehat{\mu}(k) - \widehat{\nu}(k) \right| \le \ep |k| \qquad \forall k\in\Z.
        \]
        \item Conversely, there exists a constant $C > 0$, such that if for an $0< \ep < \ep_0 = \sqrt 2$, 
        \begin{equation}
            \label{eq:momdiff_assump_linear}
            \left| \widehat{\mu}(k) - \widehat{\nu}(k) \right| \le \ep |k| \qquad \forall k\in\Z,
        \end{equation}     
        then
        \begin{equation}
            \label{eq:autocorr_conv_23}
            W_1(\mu, \nu) \le C\ep^{2/3}.
        \end{equation}
    \end{enumerate}
\end{prop}

\begin{proof}
    (a) This is \Cref{rem:dstar_leq_W1}.

    (b) We shall use the bound
    \begin{equation*}
        W_1(\mu,\nu) \le \frac{c}{K} + c\left( \sum_{0<|k|<K} \frac{|\widehat{\mu}(k) - \widehat{\nu}(k)|^2}{k^2} \right)^{1/2} \quad \text{for all } K \geq 1,
    \end{equation*}
    from \cite[Proposition~3]{borda2021equidistribution}, already mentioned above in~\eqref{eq:Borda_bound} 
    (while originally stated for integer $K$, the bound can be seen to be valid for any real 
    $K \geq 1$ with an adapted constant $c > 0$).
    We note that any possible suboptimality of this bound will not be of relevance, 
    because we will show in \Cref{ssec:gap_exists} that under the 
    hypothesis~\eqref{eq:momdiff_assump_linear} the exponent $2/3$ in \eqref{eq:autocorr_conv_23} cannot be improved. 
    Thus, it turns out to be inconsequential that what follows in this proof disregards the trivial bound $\left| \widehat{\mu}(k) - \widehat{\nu}(k) \right| \le 2$.
    
    By \eqref{eq:momdiff_assump_linear}, $| \widehat \mu(k) - \widehat \nu(k) |^2 \leq \ep^2 |k|^2$ for all $k$,
    so the bound yields
    $$W_1(\mu,\nu) \leq \frac{c}{K} + c \sqrt{2K} \ep \qquad \text{ for all } K \geq 1.$$
    We choose $K = (2/\ep^2)^{1/3} \geq 1$ (since $\ep \leq \sqrt 2$), which yields
    $$W_1(\mu,\nu) \leq c \left(\frac{\ep^2}{2}\right)^{1/3} + c \sqrt2 \left(\frac{2}{\ep^2}\right)^{1/6} \ep = C \ep^{2/3}$$
    for $C = 3 c / 2^{1/3} > 0$.
\end{proof}

Part (a) of \Cref{prop:autocorr_conv_quant} is a simple observation, but it motivates the hypothesis of part~(b). However, parts (a) and (b) are not perfect counterparts of one another, i.e., there is a ``gap'' in the  $\ep\to 0$ asymptotics.
We will show, in \Cref{prop:no-pointwise}, that for small $\ep > 0$, there is no $\xi_\ep\colon \Z\setminus\{0\} \to (0, \infty)$ such that
\[
    W_1(\mu,\nu) \le \ep \qquad \Longleftrightarrow \qquad \left| \widehat{\mu}(k) - \widehat{\nu}(k) \right| \le  \xi_\ep(k) \quad \forall k\neq 0, 
\]
and in \Cref{thm:gap}, that even the sharpest such necessary condition only yields $W_1 = \mathcal{O}(\ep^{2/3})$.
For certain measures, the gap can be closed up to logarithmic terms in~$\ep$:
\begin{remark}[Exponentially mixing systems]
\label{rem:mixing}
    Let $f \in L^2(\X,m)$ with $\int_\X f\,dm = 0$. We say that an mpt is exponentially mixing for $f$,
    if for all $k\in\Z$,
    \[
    \left| \inpr{\K^k f}{f} \right| = \left| \int_{\X} (f\circ T^k)\,\overline{f}\,dm \right| \le C \, e^{-\rho |k|}
    \]
    for some $\rho>0$ and a constant $C>0$ depending on~$f$; see~\cite{baladi2000positive}. 
    Consider two mpts with spectral
    measures $\mu_f$ and $\nu_f$ that are exponentially mixing for $f$ with the same constants
    $C,\rho$, and assume in addition the linear bound
    $|\widehat\mu_f(k)-\widehat\nu_f(k)|\le\ep|k|$ for all $k$ (cf.~\eqref{eq:momdiff_assump_linear}).
    Then
    \begin{equation}
        \label{eq:momdiff_assump_mixing}
        \left| \widehat{\mu}_{f}(k) - \widehat{\nu}_{f}(k) \right|
        \le  \min\big\{ \ep |k|, 2C\,e^{-\rho |k|} \big\} \qquad \forall k\in\Z.
    \end{equation}
    Applying~\eqref{eq:Borda_bound} to $\mu_f/\|f\|^2$ and $\nu_f/\|f\|^2$ with $K\to\infty$
    and splitting the sum at $|k| \approx \rho^{-1} \log(1/\ep)$ yields
    $W_1(\mu_{f},\nu_{f}) = \mathcal{O}\big( \ep \sqrt{\log (1/\ep)} \big)$ as $\ep \to 0$,
    with the constant depending only on $C$ and $\rho$.
\end{remark}

We note that \eqref{eq:momdiff_assump_linear}
is equivalent to $d_*(\mu,\nu) \leq \ep$.
We can thus restate \Cref{prop:autocorr_conv_quant} as follows.
\begin{cor}
    \label{cor:W1_d1_bounds}
    Let $\mu,\nu \in \PP(\T)$. Then the following statements hold.
    \begin{enumerate}[(a)]
        \item If $W_1(\mu, \nu) \le \ep$, then $d_*(\mu,\nu) \leq \ep$.
        \item There is a $C>0$, such that if $d_*(\mu,\nu) \leq \ep$ for some $0<\ep< \sqrt 2$, 
        then $W_1(\mu, \nu) \le C\ep^{2/3}$.
    \end{enumerate}
\end{cor}

It follows that the topologies induced by the $W_1$ and $d_*$ distances are equivalent.

\begin{prop}
    \label{prop:equiv_W1_d1}
    There exists $C>0$ such that for every $\mu,\nu\in\PP(\T)$ one has
    \[
    d_*(\mu,\nu) \le W_1(\mu,\nu) \le C\,d_*(\mu,\nu)^{2/3}.
    \]
\end{prop}

\begin{proof}
   Part~(a) of \Cref{prop:autocorr_conv_quant}, applied with $\ep=W_1(\mu,\nu)$, gives
\[
    \frac{|\widehat{\mu}(k)-\widehat{\nu}(k)|}{|k|} \le W_1(\mu,\nu) \qquad \forall k\neq 0,
\]
yielding $d_*(\mu,\nu)\le W_1(\mu,\nu)$.
Conversely, let $\ep=d_*(\mu,\nu)$. 
If $0 < \ep<\ep_0 = \sqrt2$, part~(b) of \Cref{prop:autocorr_conv_quant} gives $W_1(\mu,\nu)\le C_0\ep^{2/3}$, 
with $C_0 > 0$ independent of $\mu,\nu,\ep$.
For $\ep\ge\ep_0$, compactness of $\T$ gives 
$W_1(\mu,\nu)\le \mathrm{diam}(\T) \le \mathrm{diam}(\T)\ep_0^{-2/3}\ep^{2/3}$.
Thus with $C = \max\{C_0, \mathrm{diam}(\T)\ep_0^{-2/3}\}$, 
we have $W_1(\mu,\nu)\le C\, d_*(\mu,\nu)^{2/3}$ for all probability
measures $\mu,\nu$ on $\T$.
\end{proof}

\begin{remark}
For any Fourier-based metric $d_\omega$ for which $\omega \in \Omega$ satisfies $a k \leq \omega_k \leq A k$ for some $a, A > 0$, one analogously gets the two-sided bound $\smash{ a d_\omega \leq W_1 \leq C A^{2/3} d_\omega^{2/3} }$.
\end{remark}

Next we turn to showing that the exponent $2/3$ is sharp. This will be done in \Cref{thm:lowerW1bound}.

\subsection{A sharp lower bound for $W_1$ via Rudin--Shapiro polynomials}
\label{ssec:gap_exists}

We work on $\T = \R/(2\pi\Z) \cong [0,2\pi)$ with normalized Lebesgue measure~$\lambda$ 
and the conventions of \Cref{ssec:fourier-metrics}.
For probability measures\footnote{By homogeneity, \eqref{eq:W1CDF} holds equally 
for any two positive measures of equal mass.} $\mu, \nu$ on~$\T$,
\begin{equation}
    \label{eq:W1CDF}
    W_1(\mu,\nu) = 2 \pi \inf_{a \in \R} \|F_\mu - F_\nu - a\|_1,
\end{equation}
with $F_\mu(\theta) = \mu([0,\theta))$ the cumulative distribution function (CDF); see~\cite[Corollary~3.8]{cabrelli1995kantorovich} or~\cite[equation~(10)]{rabin2011transportation}. Since both are
probability measures, $|\widehat\mu(k) - \widehat\nu(k)| \leq 2$ for all~$k$.

\begin{theorem}
\label{thm:lowerW1bound}
There exists a constant $c > 0$ such that
for every $0 < \eta < \eta_0 = 1 / (8 \sqrt 2) \approx 0.088$, there exists
an absolutely continuous probability measure $\mu_\eta$ on~$\T$ with
\[
  |\widehat \lambda(k) - \widehat\mu_\eta(k)| \leq \eta\, |k|
  \quad \text{for all } k \in \Z \setminus\{0\},
\]
and
\[  W_1(\lambda, \mu_\eta) \geq c\, \eta^{2/3}.\]
Moreover, there exists an $M \leq (4 \eta)^{-2/3}$ such that $\widehat \lambda(k) - \widehat\mu_\eta(k) = 0$ for all $|k| \geq M$. 
\end{theorem}

\begin{remark}
    We point out similarities of \Cref{thm:lowerW1bound} with the Erd{\H o}s--Tur{\'a}n inequality~\cite{erdosturan1948a,erdosturan1948b} and its sharpness.
    For a set $X = \{x_1, \dots, x_N\} \subset [0,1)$, 
    the discrepancy $D_N(X)$ is a kind of distance between 
    the empirical measure of $X$ and the uniform distribution on~$[0,1]$, 
    see \Cref{app:weighted} for details. 
    The Erd{\H o}s--Tur{\'a}n inequality bounds $D_N(X)$ from above 
    by a quantity including the Fourier coefficients of this empirical measure, 
    which is similar to the right-hand side of~\eqref{eq:Borda_bound} 
    (but uses the $\ell_1$ norm instead of the $\ell_2$ norm).
    It is shown in~\cite[Theorem~1]{ruzsa1994inequality} that in the worst case 
    it can happen that the bound is at least of order~$N^{-2/3}$ 
    while $D_N(X) \le 2/N$. Although our bound in \Cref{thm:lowerW1bound} 
    is a lower bound on the distance measures, similarities in the objects of 
    consideration and the appearance of the exponent $2/3$ in both bounds might 
    hint at a deeper connection between these results. 
    We will not pursue this any further here, but note that Rudin--Shapiro polynomials, 
    a tool used by Ruzsa to show~\cite[Theorem~1]{ruzsa1994inequality}, 
    will also appear in our proof below.

    We also note that connections between the Erd{\H o}s--Tur{\'a}n inequality and Berry--Esseen bounds have been established in~\cite{niederreiter1973berry}. Steinerberger~\cite{steinerberger2021wasserstein} also explores upper and lower bounds of Wasserstein distances of absolutely continuous probability measures by expressions involving their Fourier coefficients.
\end{remark}

We shall summarize the main idea of the proof. 
Bounding $W_1(\lambda, \mu_\eta)$ from below corresponds to finding a lower bound on 
$\|G\|_1$ where $G = F_{\mu_\eta} - F_\lambda$. For $\tilde G\in L^\infty(\T)$ it holds that 
\[\|\tilde G\|_2^2 \leq \|\tilde G\|_\infty \|\tilde G\|_1,\] 
so we would like to find $\tilde G$ such that $\|\tilde G\|_\infty$ 
(which itself is bounded below by $\|\tilde G\|_2$) is as close as possible 
to $\|\tilde G\|_2$. It is known that if $\tilde G$ is a Rudin--Shapiro polynomial 
(a polynomial on the unit circle of degree $M-1$ with coefficients in $\{1, -1\}$ 
arising from the Rudin--Shapiro sequence), 
then there exists a constant $\tilde c>1$ such that 
$\|\tilde G\|_2 \leq \|\tilde G\|_\infty \leq \tilde c \sqrt{M} = \tilde c \|\tilde G\|_2$.
The proof consists of finding $\mu_\eta$ (approximating the Lebesgue measure $\lambda$)
with density $\rho_\eta$ such  
that $\smash{ G(\theta) = \int_0^\theta (\rho_\eta - 1) \, d\lambda = \eta \cdot \tilde G(\theta) }$, 
where $\tilde G$ is such a Rudin--Shapiro polynomial 
(i.e.~$\rho_\eta$ is $\eta \cdot \tilde G'$ up to a constant). 
Here $M$, the degree of the polynomial, ends up depending on $\eta$ with an exponent that one can choose.
It can be gleaned from the proof below, that the ``optimal'' exponent $2/3$ arises from the balance
\[
  \underbrace{\eta\sqrt{M}}_{\text{lower bound on } \|G\|_1}
  \quad \text{maximized subject to} \quad
  \underbrace{\eta M^{3/2} \leq \text{const}}_{\text{positivity of } \rho_\eta}.
\]

\subsubsection{Rudin--Shapiro polynomials}

\begin{lemma}[Rudin~\cite{Rudin}, Shapiro~\cite{Shapiro}]\label{lem:RS}
Define $P_0 = Q_0 = 1$ and
\begin{align*}
  P_{n+1}(\theta) &= P_n(\theta) + e^{i \cdot 2^n\theta}\, Q_n(\theta),\\
  Q_{n+1}(\theta) &= P_n(\theta) - e^{i \cdot 2^n\theta}\, Q_n(\theta).
\end{align*}
Then for $n \geq 0$ we have $P_n(\theta) = \sum_{k=0}^{2^n-1} r_k\, e^{ik\theta}$ with
$r_k \in \{+1,-1\}$, and
\[
  |P_n(\theta)|^2 + |Q_n(\theta)|^2 = 2^{n+1}
  \qquad \text{for all } \theta \in \T.
\]
In particular, $\|P_n\|_\infty \leq \sqrt{2\cdot 2^n}$.
\end{lemma}

As these facts are well known, we only include the proof of the relevant norm bound for completeness:

\begin{proof}[Proof of the $L^\infty$ bound]
We proceed by induction, the case $n=0$ being trivial. For the inductive step,
writing $\alpha = P_n$, $\beta = Q_n$, $\omega = e^{i \cdot 2^n\theta}$, we get
\[
  |P_{n+1}|^2 + |Q_{n+1}|^2
  = |\alpha+\omega\beta|^2 + |\alpha-\omega\beta|^2
  = 2(|\alpha|^2 + |\beta|^2)
  = 2 \cdot 2^{n+1}.
  \qedhere
\]
\end{proof}

\subsubsection{Proof of \texorpdfstring{\Cref{thm:lowerW1bound}}{Theorem}}

Fix $\eta \in \left(0,\eta_0\right)$, choose\footnote{The choice 
of $\eta < \eta_0 = 1/(8\sqrt2)$ ensures $(4\eta)^{-2/3} > 2$, 
so that $n \geq 1$.} $n \in \N$ such that $2^n \leq (4\eta)^{-2/3} < 2^{n+1}$, and set $M = 2^n$. 

\vspace{0.2cm}
We construct $\mu_\eta$ as a perturbation of $\lambda$.
For this, let $r_0, \ldots, r_{M-1}$ be the Rudin--Shapiro coefficients, 
recall the $n$-th Rudin--Shapiro polynomial
$P_n(\theta) = \sum_{k=0}^{M-1} r_k e^{i k \theta}$, 
and define
$$
  \psi(\theta) = \mathrm{Re}\left( \frac{P_n'(\theta)}{i} \right) 
  = \sum_{k=1}^{M-1} k\, r_k\, \cos(k\theta), 
$$
which satisfies $\|\psi\|_\infty \leq \| P'_n \|_\infty$. 

By Bernstein's inequality, the derivative of a degree-$M$ polynomial $P$
on the unit circle in $\C$ is bounded as $\sup_{|z| = 1} | P'(z) | \leq M \cdot \sup_{|z| = 1} | P(z) |$.
Writing $P_n(\theta) = P(e^{i \theta})$ with $P(z) = \sum_{k=0}^{M-1} r_k z^k$ 
we have $|P_n'(\theta)| = |P'(e^{i \theta})|$, and hence
$$
\|\psi\|_\infty 
\leq \|P_n'\|_\infty
= \sup_{|z|=1} | P'(z) |
\leq M  \sup_{|z|=1} | P(z) |
= M \|P_n\|_\infty \leq \sqrt 2 M^{3/2},
$$
where the last inequality follows from \Cref{lem:RS}.

We define the function $\rho_\eta(\theta) = 1 + 2\eta\, \psi(\theta)$, and note
$$\rho_\eta(\theta) \geq 1 - 2\eta\|\psi\|_\infty 
\geq 1 - 2 \sqrt 2 \eta M^{3/2} \geq 1 - 2 \sqrt 2 \eta (4 \eta)^{-1} = 1 - 1/\sqrt2 > 0.$$
Since $\int_\T \psi(\theta) \, d\lambda(\theta) = 0$, this implies that 
$$d\mu_\eta = \rho_\eta\, d\lambda$$
defines a probability measure on $\T$ with density $\rho_\eta$ (absolutely continuous with respect to $\lambda$).

We now proceed to analyze the difference between the CDFs $F_{\mu_\eta}$ and $F_\lambda$.
A standard calculation yields that the Fourier coefficients of $\psi$ are $\smash{ \widehat \psi(k) = |k| r_{|k|} / 2 }$ for $1 \leq |k| < M $ and zero otherwise.
Hence $\sigma = \mu_\eta - \lambda$ satisfies
\[
  \widehat\sigma(k) = 2\eta\, \widehat\psi(k) 
  = \begin{cases} \eta\, |k|\, r_{|k|}, \quad & \text{for } 1 \leq |k| < M, \\ 0, \quad & \text{otherwise.} \end{cases}
\]
In particular, $|\widehat\sigma(k)| \leq \eta|k|$ for all $k \in \Z$. We define
$$G(\theta) = F_{\mu_\eta}(\theta) - F_\lambda(\theta) = \int_0^\theta 2\eta\, \psi(t)\, d\lambda(t)
  = \frac{\eta}{\pi}\sum_{k=1}^{M-1} r_k \sin(k\theta).$$ 
We observe that its Fourier coefficients satisfy $\widehat G(0) = 0$, as well as
\begin{equation}\label{eq:Gfour}
  \widehat G(k) = \frac{\widehat\sigma(k)}{2\pi ik}
  = \frac{\eta\, r_{|k|}}{2\pi i\, \mathrm{sign}(k)}
  \qquad \text{for } 1 \leq |k| < M,
\end{equation}
and $\widehat G(k) = 0$ for $|k| \geq M$.
In particular\footnote{Intuitively, the linear growth $|\widehat\sigma(k)| = \eta|k|$ and the $1/|k|$ from
integration cancel, producing a \emph{flat} Fourier spectrum
for~$G$.},
\begin{equation}\label{eq:G_flat}
  \big|\widehat G(k)\big| = \frac{\eta}{2\pi}
  \qquad \text{for all } 1 \leq |k| < M.
\end{equation}

\vspace{0.5cm}
Next, we compute the $L^2$ and $L^\infty$ norms of $G$, to obtain a lower bound on $\|G\|_1$. 
By Parseval's identity and~\eqref{eq:G_flat}, we have
\begin{equation}\label{eq:L2}
  \|G\|_2^2
  = \sum_{1 \leq |k| \leq M-1} |\widehat G(k)|^2
  = \frac{\eta^2(M-1)}{2\pi^2}.
\end{equation}

To bound $\| G \|_\infty$, we recall that 
$G(\theta) = \sum_{k \neq 0} \widehat G(k)\, e^{ik\theta} = \tfrac{\eta}{\pi} \sum_{k=1}^{M-1} r_k\, \sin(k\theta)$, 
and consider $R(\theta) = \sum_{k=1}^{M-1} r_k\, e^{ik\theta}$,
which is the $n$-th Rudin--Shapiro polynomial
without the $k = 0$ term, $R(\theta) = P_n(\theta) - r_0$. \Cref{lem:RS} gives us
$|R(\theta)| \leq |P_n(\theta)| + 1 \leq \sqrt{2M} + 1$.
Since $|\sin(k\theta)| = |\mathrm{Im}(e^{ik\theta})|$, 
we have $|\sum_{k=1}^{M-1} r_k \sin(k\theta)| = | \mathrm{Im}(R(\theta))| \leq |R(\theta)|$,
hence
\begin{equation}\label{eq:Linfty}
  \|G\|_\infty
  \leq \frac{\eta}{\pi}\, (\sqrt{2M} + 1)
  \leq \frac{3\eta\sqrt{M}}{\pi} .
\end{equation}

For any $G \in L^2(\T,\lambda)$,
$\|G\|_2^2 = \int_{\T} |G|^2 \, d\lambda \leq \|G\|_\infty \cdot \|G\|_1$. 
Using \eqref{eq:L2} and~\eqref{eq:Linfty} we obtain
\begin{equation}\label{eq:L1_lower}
  \|G\|_1 \geq \frac{\|G\|_2^2}{\|G\|_\infty} 
  \geq \frac{\eta^2 (M-1) /(2\pi^2)}{3\eta\sqrt{M}/\pi}
  = \frac{\eta (M-1)}{6\pi\sqrt{M}}
  \geq \frac{\eta\sqrt{M}}{12\pi}
  \qquad (\text{as } M = 2^n \geq 2).
\end{equation}
Since $M > \frac{1}{2} (4 \eta)^{-2/3}$, this yields $\|G\|_1 \geq c' \eta^{2/3}$ with 
$c' = 1 / (4^{1/3} \cdot 12 \sqrt 2 \pi)$.

Finally, we leverage the bound on $\|G\|_1$ to lower-bound $W_1(\lambda, \mu_\eta)$. 
Since $G$ has mean zero (as $\widehat G(0) = 0$), we have for every $a \in \R$
that $\| G - a \|_1 \geq |\int_{\T}  (G - a) \, d\lambda | = |a|$, and hence
$\| G \|_1 \leq \| G - a \|_1 + |a|  \leq 2 \| G - a \|_1$. 
It follows that
\[
  W_1(\lambda, \mu_\eta) = 2 \pi \inf_{a \in \R} \|G-a\|_1\geq \pi \, \|G\|_1
  \geq \pi c'\eta^{2/3}, 
\]
finishing the proof with $c = \pi c'$.
\qed

\subsection{A sharper bound on Fourier coefficients}
\label{ssec:sharper}

The bound in part (a) of \Cref{prop:autocorr_conv_quant} can be sharpened.

\begin{prop}
    \label{prop:sharper_Four_bound}
    Let $\mu,\nu$ be probability measures on $\T$ such that $W_1(\mu,\nu) \le \ep$. Then
    \begin{equation}
        \label{eq:sharper_Four_bound}
        \left| \widehat{\mu}(k) - \widehat{\nu}(k) \right| \le \left\{ \begin{array}{ll}
            2\sin\left( \frac12 |k|\ep \right), & |k|\ep \le \pi \\
            2, & \text{otherwise}.
        \end{array} \right.
    \end{equation}
\end{prop}

\begin{proof}
    We shall use the characterization of the Wasserstein-1 metric through couplings. To this end, let $\Gamma(\mu,\nu) = \left\{ \Pi \in \PP\left(\T\times\T\right) \mid M_1\Pi = \mu,\ M_2\Pi = \nu \right\}$, where $M_1\Pi,M_2\Pi$ are the marginals of $\Pi$ on the first and second components, respectively. That is, $M_1\Pi(A) = \Pi(A \times [0,2\pi))$ and $M_2\Pi(B) = \Pi([0,2\pi) \times B)$ for all measurable~$A,B \subset [0,2\pi)$. One has that 
    \[
    W_1(\mu,\nu) = \inf_{\Pi\in\Gamma(\mu,\nu)} \iint d_{\T}(x,y)\,d\Pi(x,y),
    \]
    where $d_{\T}(\cdot,\cdot)$ is the distance on the circle~$\T$, taking values in~$[0,\pi]$.
    Considering the measurable map $\tau \colon \T\times \T \to [0,\pi]$, $\tau (x,y) = d_{\T}(x,y)$, and the pushforward $\widetilde{\Pi} = \Pi\circ \tau^{-1}$ of $\Pi$ by~$\tau$, we can also write
    \begin{equation}
        \label{eq:W1characterization_pushforward}
        W_1(\mu,\nu) = \inf_{\Pi \in \Gamma(\mu,\nu)} \int_0^{\pi} \vartheta\,d\widetilde{\Pi}(\vartheta).
    \end{equation} 
    
    For $k=0$ both sides of~\eqref{eq:sharper_Four_bound} vanish, since $\widehat\mu(0)=\widehat\nu(0)=1$.
    Let therefore $k\in\Z\setminus\{0\}$ and $\Pi\in \Gamma(\mu,\nu)$ be arbitrary. The difference in Fourier coefficients can now be written as
    \begin{align*}
        \left| \widehat{\mu}(k) - \widehat{\nu}(k) \right| &= \left| \int_{\T} e^{-ik\theta}\,d(\mu-\nu)(\theta) \right| \\
        &= \left| \iint_{\T\times \T} e^{-ik\theta_1}\,d\Pi(\theta_1,\theta_2) - \iint_{\T\times \T} e^{-ik\theta_2}\,d\Pi(\theta_1,\theta_2) \right| \\
        &= \left| \iint_{\T\times \T} \left(e^{-ik\theta_1} - e^{-ik\theta_2}\right)\,d\Pi(\theta_1,\theta_2) \right| \\
        &\le \iint_{\T\times \T} \big|e^{-ik\theta_1}\big| \big| 1-e^{ik(\theta_1-\theta_2)} \big| \,d\Pi(\theta_1,\theta_2) \\
        &=\iint_{\T\times \T} \big| 1-e^{ik|\theta_1-\theta_2|} \big| \,d\Pi(\theta_1,\theta_2) \\
        &= \int_0^{\pi} \big| 1- e^{ik \vartheta} \big| \,d\widetilde{\Pi}(\vartheta),
    \end{align*}
    where the last two equalities used $|1-e^{ik(x-y)}| = |1-e^{ik|x-y|}|$ 
    (as $d_\T(x,y)\equiv\pm|x-y| \pmod{2\pi}$) and the definition of the pushforward $\widetilde\Pi$.
    We define the concave function $\chi_k\colon [0,\infty) \to \R$ as
    \[
    \chi_k(\vartheta) = 
    \begin{cases} 
    2\sin\left(\frac12 |k|\vartheta\right), \quad & \vartheta \leq \pi / |k|, \\ 
    2, \quad & \vartheta > \pi / |k|,
    \end{cases}
    \]
    observing $\chi_k(\vartheta) \geq \big| 1- e^{ik \vartheta} \big|$ with equality for $\vartheta \in [0,\frac{\pi}{|k|} \big]$.
    Jensen's inequality now gives
    \begin{equation}
        \label{eq:sharper_bound_Jensen}
        \left| \widehat{\mu}(k) - \widehat{\nu}(k) \right| \leq \int_0^{\pi} \chi_k(\vartheta) \,d\widetilde{\Pi}(\vartheta)
        \le \chi_k \left( \int_0^\pi \vartheta\, d\widetilde{\Pi}(\vartheta) \right).
    \end{equation}
    As the leftmost expression in~\eqref{eq:sharper_bound_Jensen} is independent of the coupling $\Pi$, we finally obtain that
    \[
        \left| \widehat{\mu}(k) - \widehat{\nu}(k) \right| \le \inf_{\Pi \in\Gamma(\mu,\nu)} \chi_k \left( \int_0^\pi \vartheta\, d\widetilde{\Pi}(\vartheta) \right)
        = \chi_k \left( \inf_{\Pi \in\Gamma(\mu,\nu)} \int_0^\pi \vartheta\, d\widetilde{\Pi}(\vartheta) \right) 
        \leq \chi_k(\ep),
    \]
    where the equality follows from $\chi_k$ being non-decreasing and continuous, and the last inequality from~\eqref{eq:W1characterization_pushforward}, $W_1(\mu,\nu)\le\ep$, and monotonicity of $\chi_k$. Since $\chi_k(\ep)$ is
    precisely the right-hand side of~\eqref{eq:sharper_Four_bound} (for every $\ep>0$), this completes the proof.
\end{proof}

The $k$-dependent part of the bound \eqref{eq:sharper_Four_bound} sharpens \Cref{prop:autocorr_conv_quant}(a), since $2\sin(\frac12 |k|\ep) \le |k|\ep$.
Moreover, for every fixed $k \neq 0$ and $\ep > 0$ the bound~\eqref{eq:sharper_Four_bound} is attained, so it cannot be improved without further assumptions on the measures $\mu$ and~$\nu$. 
Indeed, if $|k|\ep \le \pi$, take $\mu = \delta_0$ and $\nu = \delta_{\ep}$, which satisfy $W_1(\mu,\nu)=\ep$ and
$|\widehat{\mu}(k) - \widehat{\nu}(k)| = |1-e^{-ik\ep}| = 2\sin(\tfrac12 |k|\ep)$.
If $|k|\ep > \pi$, take $\mu = \delta_0$ and $\nu = \delta_{\pi/|k|}$, which satisfy $W_1(\mu,\nu) = \pi/|k| < \ep$ and
$|\widehat{\mu}(k) - \widehat{\nu}(k)| = |1-e^{-i\pi}| = 2$.

One may wonder whether assuming this improved bound for the distance of Fourier coefficients instead of~\eqref{eq:momdiff_assump_linear} improves the exponent $2/3$ in part (b) of \Cref{prop:autocorr_conv_quant}. 
As \Cref{thm:gap} below shows, this is not the case: even the strongest pointwise
(in~$k$) condition that is \emph{necessary} for $W_1(\mu,\nu)\le\ep$ 
only yields $W_1(\mu,\nu)=\mathcal{O}(\ep^{2/3})$, and this order is
attained. Thus the exponent $2/3$ is not an artifact of the linear bound $|k|\ep$ used
in~\eqref{eq:momdiff_assump_linear}.

\subsection{No pointwise Fourier characterization of $W_1$}
\label{sec:no-pointwise}

In this subsection we characterize the mismatch between the $W_1$ and $d_\omega$ metrics 
from various perspectives: they are not bilipschitz equivalent, $W_1$ is not a function of $d_\omega$, and the two do not give rise to the same notion of metric balls. Moreover, their mismatch is quantified by an intrinsic exponent $2/3$, which is made precise in \cref{thm:gap}.

\subsubsection{$W_1$ and $d_\omega$ are not bilipschitz equivalent}

\begin{defn}
Two metrics $d, d'$ on $\PP(\T)$ are \emph{bilipschitz equivalent} 
(or \emph{strongly equivalent}) 
if there exist constants $c, C > 0$ such that 
$c\,d(\mu,\nu) \leq d'(\mu,\nu) \leq C\,d(\mu, \nu)$ for all $\mu, \nu \in \PP(\T)$.
\end{defn} 

We have the following corollary to \Cref{thm:lowerW1bound}.

\begin{cor}\label{cor:no-equivalence}
    There is no $\xi \colon \Z \setminus\{0\} \to (0, \infty)$ 
    and no constants $c, C > 0$ such that
\[
  c\,W_1(\mu,\nu) \;\le\; \sup_{k \neq 0}\frac{|\widehat\mu(k)-\widehat\nu(k)|}{\xi(k)}
  \;\le\; C\,W_1(\mu,\nu)
  \qquad \text{for all } \mu,\nu \in \PP(\T).
\]
In particular, there is no $\omega \in \Omega$ such that
$d_\omega$ and $W_1$ are bilipschitz equivalent on $\PP(\T)$.
\end{cor}

\begin{proof}
Assume such $\xi, c, C$ exist and write $d_{\xi}(\mu,\nu) = \sup_{k\neq0}
|\widehat\mu(k)-\widehat\nu(k)| / \xi(k) \in [0, \infty]$.
Fix $k \neq 0$ and apply the upper bound to $\mu = \delta_0$, $\nu = \delta_{\pi/|k|}$,
for which $W_1(\mu,\nu) = \pi/|k|$ and
$|\widehat\mu(k)-\widehat\nu(k)| = |1 - e^{-i\pi}| = 2$.
This gives $2/\xi(k) \le C\pi/|k|$, that is,
\begin{equation}\label{eq:f_upper}
  \frac{|k|}{\xi(k)} \leq \frac{C\pi}{2} \qquad \text{for all } k \neq 0 .
\end{equation}
Let now $\mu_\eta$, $0 < \eta < \eta_0$, be the family from
\Cref{thm:lowerW1bound}, so that $|\widehat \lambda(k) - \widehat\mu_\eta(k)|
\le \eta |k|$ for all $k \neq 0$ and $W_1(\lambda,\mu_\eta) \ge \tilde c\,\eta^{2/3}$
for some $\tilde c > 0$. Combining the lower bound with \eqref{eq:f_upper},
\[
  c\,\tilde c\,\eta^{2/3}
  \;\le\; c\,W_1(\lambda,\mu_\eta)
  \;\le\; d_{\xi}(\lambda,\mu_\eta)
  \;=\; \sup_{k\neq 0}\frac{|\widehat \lambda(k)-\widehat\mu_\eta(k)|}{\xi(k)}
  \;\le\; \eta\,\sup_{k\neq0}\frac{|k|}{\xi(k)}
  \;\le\; \frac{C\pi}{2}\,\eta,
\]
i.e.\ $2c\,\tilde c/(C\pi) \le \eta^{1/3}$, which fails for $\eta$ small enough.
\end{proof}

\subsubsection{$W_1$ is not a reparameterization of $d_\omega$, and their $\ep$-balls do not coincide}

Recall that $\lambda$ is the normalized Lebesgue measure on $\T$. We construct an example inspired by \cite{krenedits2012three}\footnote{
The CDFs used here and their inequality in $L^1$ norm are originally due to Hardy and Littlewood, see \cite{hardylittlewood1935}. They are part of a larger family of three-term functions on the circle of the form $f_\pm = 1 + e_1 \pm e_{k+2}$ for some $k$, which have been studied extensively in, e.g., \cite{mcgehee1981,krenedits2012three,Mockenhaupt1996}. 
}
showing that the metrics $d_\omega$ and $W_1$ cannot coincide, even under a reparameterization. For $0 < \kappa < 1/4$, define 
\[
d \mu_\kappa^{\pm}(\theta) = (1 \pm \kappa \cos \theta + 3 \kappa \cos 3 \theta) d \lambda(\theta),
\]
which are (positive) probability measures on $\T$, satisfying
\[
|\widehat \lambda(k) - \widehat \mu_\kappa^{\pm} (k)  | = 
\begin{cases}
    \kappa/2, \quad & k = \pm 1, \\
    3 \kappa/2, \quad & k = \pm 3, \\
    0, \quad & \text{otherwise}.
\end{cases}
\]
Hence, for every $\omega \in \Omega$ we have $d_\omega(\lambda, \mu_\kappa^-) = d_\omega(\lambda, \mu_\kappa^+) = c_\omega \kappa$, with $c_\omega = \max\{1 / (2 \omega_1), 3 / (2 \omega_3) \}$. 

On the other hand, $F_{\mu_\kappa^\pm}(\theta) - F_\lambda(\theta) = \frac{\kappa}{2\pi}\, g_\pm(\theta)$
with $g_\pm(\theta) = \sin 3\theta \pm \sin\theta$. Since $g_\pm$ is odd, 
$\|g_\pm - c\|_1 = \tfrac12\|g_\pm - c\|_1 + \tfrac12\|g_\pm + c\|_1 \geq \|g_\pm\|_1$ for all $c\in\R$,
so by \eqref{eq:W1CDF}, $W_1(\lambda,\mu_\kappa^\pm) = \kappa\,\|g_\pm\|_1$. 
A short calculation\footnote{Writing
$g_+ = 4\sin\theta\cos^2\theta$ and $g_- = 2\sin\theta\cos 2\theta$, and substituting $u = \cos\theta$, one obtains
\[
  \|g_-\|_1 = \frac{2}{\pi}\int_{-1}^{1} |2u^2-1|\,du = \frac{4(2\sqrt2-1)}{3\pi},
    \qquad
  \|g_+\|_1 = \frac{2}{\pi}\int_{-1}^{1} 2u^2\,du = \frac{8}{3\pi}.
\]} yields $a = \|g_-\|_1 = 4(2\sqrt2-1)/ (3\pi)$ and 
$b = \|g_+\|_1 = 8/(3\pi)$, and hence
\[
W_1(\lambda, \mu_\kappa^-) = a\kappa < b \kappa = W_1(\lambda, \mu_\kappa^+).
\]

We immediately get the following corollary:
\begin{cor}\label{cor:no-reparam}
    There exists no $\omega \in \Omega$ and $h \colon \R \to \R$ such that $W_1 = h \circ d_\omega$
    on $\PP(\T) \times \PP(\T)$.
\end{cor}

Moreover, no pointwise Fourier condition characterizes small $W_1$-balls around $\lambda$:

\begin{prop}\label{prop:no-pointwise}
    Let $0 < \ep < 2/(3\pi)$. There is no $\xi_\ep\colon \Z\setminus\{0\} \to (0,\infty)$ such that,
    for all $\mu \in \PP(\T)$,
    \[
        W_1(\lambda,\mu) < \ep \iff |\widehat\lambda(k) -\widehat\mu(k)| < \xi_\ep(k) \quad \forall k \neq 0,
    \]
    and the same holds if either or both strict inequalities are replaced by non-strict ones.
    In particular, for every $\omega \in \Omega$ and $r > 0$, the open (or closed) $W_1$-ball of
    radius~$\ep$ around $\lambda$ differs from the open (or closed) $d_\omega$-ball of radius $r$ around $\lambda$.
\end{prop}

\begin{proof}
    Since $\ep/b < 1/4$ and $a < b$, we can choose
    $\kappa \in \big(\ep/b,\ \min\{1/4,\ \ep/a\}\big)$. Then
    \[
        W_1(\lambda,\mu_\kappa^-) = a\kappa < \ep < b\kappa = W_1(\lambda,\mu_\kappa^+),
    \]
    so $\mu_\kappa^-$ lies in both the open and the closed $W_1$-ball of radius $\ep$ around $\lambda$,
    while $\mu_\kappa^+$ lies in neither. On the other hand,
    $| \widehat\lambda(k) - \widehat\mu_\kappa^+(k)| = | \widehat\lambda(k) - \widehat\mu_\kappa^-(k) |$
    for all $k$, so $\mu_\kappa^+$ satisfies the right-hand side of the equivalence if and only if $\mu_\kappa^-$ does. Hence the equivalence fails for any choice of $\xi_\ep$.
    The same argument applies to $d_\omega(\lambda, \cdot) < r$ and $\leq r$, since $d_\omega(\lambda, \mu_\kappa^+) = d_\omega(\lambda, \mu_\kappa^-)$.
\end{proof}

\subsubsection{A sharp quantitative obstruction: the intrinsic exponent $2/3$}

We now quantify how much is lost by replacing the condition ``$W_1(\mu,\nu)\leq \ep$'' with the sharpest necessary pointwise condition.
For $\ep > 0$, we define
\[
E_\ep(k) = \sup\big\{|\widehat\mu(k)-\widehat\nu(k)| : \mu,\nu\in\PP(\T),\ W_1(\mu,\nu)\le\ep\big\},
  \qquad k\in\Z\setminus\{0\}, 
\]
the $k$-th coordinate ``Fourier radius'' of Wasserstein-1 $\ep$-balls, and 
\[
\Psi(\ep) = \sup\big\{W_1(\mu,\nu):\mu,\nu\in\PP(\T),\ |\widehat\mu(k)-\widehat\nu(k)|\le E_\ep(k)\ \forall k\neq0\big\}.
\]
We will show that $c_0 \ep^{2/3} \leq \Psi(\ep) \leq C_0 \ep^{2/3}$ for some $c_0, C_0 > 0$. We first prove the following:

\begin{lemma}\label{lem:envelope}
For all $\ep>0$ and $k\neq0$,
\[
  E_\ep(k) \leq \min\{|k|\ep, 2\}, \quad \text{ and } \quad E_\ep(k) \geq \tfrac{2}{\pi} |k| \ep \text{ whenever } |k| \ep \leq \pi.
\]
\end{lemma}

\begin{proof}
The upper bound is \Cref{prop:sharper_Four_bound}. 
For the lower bound, let $k \neq 0$ with $|k|\ep \leq \pi$; in particular $\ep \leq \pi$.
The measures $\mu = \delta_0$ and $\nu = \delta_\ep$ satisfy $W_1(\mu,\nu) = \ep$ and
$|\widehat \mu(k) - \widehat \nu(k)| = 2 \sin(|k|\ep/2)$.
Using $\sin y \geq \tfrac{2}{\pi}y$ on $[0,\pi/2]$, we obtain
$E_\ep(k) \geq 2\sin(|k|\ep/2) \geq \tfrac{2}{\pi}|k|\ep$.
\end{proof}

\begin{theorem}\label{thm:gap}
Let $\eta_0 = 1 / (8 \sqrt 2)$, then there are constants $c_0, C_0 > 0$ 
($c_0 = 2^{-2/3} c$, $c > 0$ from \Cref{thm:lowerW1bound}; 
$C_0 = C > 0$ from \Cref{prop:autocorr_conv_quant}(b)), such that
\[
  c_0\,\ep^{2/3}\ \le\ \Psi(\ep)\ \le\ C_0\,\ep^{2/3}
  \qquad\text{for all } 0<\ep< 2\eta_0.
\]
\end{theorem}

\begin{proof}
By \Cref{lem:envelope}, any pair $\mu,\nu$ admissible
in the definition of $\Psi(\ep)$ satisfies
$|\widehat\mu(k)-\widehat\nu(k)|\le\min\{|k|\ep,2\}$ for all $k$.
\Cref{prop:autocorr_conv_quant}(b) gives $W_1(\mu,\nu)\le C\ep^{2/3}$, yielding the upper bound.

For the lower bound we use \Cref{thm:lowerW1bound}: for $\eta = \ep/2 < \eta_0 < 1$, 
there exists a $\mu_\eta \in \PP(\T)$ and $M \leq (4 \eta)^{-2/3}$,
such that 
$|\widehat \lambda(k)-\widehat\mu_\eta(k)| \leq \eta |k|$ for all $k \neq 0$, 
$\widehat \lambda(k) - \widehat \mu_\eta(k) = 0$ for all $|k| \geq M$, and $W_1(\lambda, \mu_\eta) \geq c\, \eta^{2/3}$.

We claim that $|\widehat \lambda(k) - \widehat \mu_\eta(k)|\le E_\ep(k)$ for all $k\neq0$.
This holds trivially for $|k|\ge M$, and
for $1\le|k|<M$ we estimate, using $M\le(4\eta)^{-2/3}$ and $\eta<1$,
\[
  |k|\ep<M\ep=2M\eta\le2(4\eta)^{-2/3}\eta=2\cdot4^{-2/3}\eta^{1/3}< 2\cdot4^{-2/3}<\pi,
\]
so that, by \Cref{lem:envelope},
\[
  E_\ep(k) \ge \tfrac{2}{\pi}|k|\ep=\tfrac{4}{\pi}|k|\eta \ge |k|\eta \ge |\widehat\mu_\eta(k) - \widehat \lambda(k)| .
\]
Hence 
$\Psi(\ep) \geq W_1(\lambda,\mu_\eta)\ge c\eta^{2/3}=2^{-2/3}c\,\ep^{2/3}$.
\end{proof}

\section{Circle rotations and regularity of observables}
\label{sec:circle_rotation}

When considering spectral measures of dynamical systems, we have seen already in \Cref{rem:mixing} that the interaction of the dynamical system and the observables can give rise to more specific statements about the relationship of the Wasserstein distance and the Fourier coefficients of these measures. Here we will continue exploring these relationships for relatively simple systems: circle rotations.

In particular, while sufficiently smooth observables imply the same asymptotics in $W_1$ and $d_*$ (\Cref{ssec:smooth_observable}), less regularity can cause the $W_1$ distance of the associated spectral measures (\Cref{ssec:arbitrary_rate}) and the differences of their Fourier coefficients (\Cref{ssec:momdiff}) to decay with different speeds as~$T_n \xrightarrow{w} T$.
To establish the maximal gap from \Cref{thm:lowerW1bound} (i.e., the exponent $2/3$) with spectral measures, we use a skew rotation in \Cref{ssec:realizing the gap}.

\subsection{Smooth observables}
\label{ssec:smooth_observable}

Let $\X = \R/\Z$, identified with $[0, 1)$, and let $\lambda$ be the Lebesgue measure.
For $\alpha,\alpha_0 \in \R$, let $T\colon \X \to \X$, $x \mapsto x+\alpha
\bmod 1$ and $T_0\colon \X \to \X$, $x \mapsto x+\alpha_0 \bmod 1$ be two
Lebesgue-preserving bijective maps, and write $\ep = |\alpha - \alpha_0|$. Let $f \in L^2(\X,\lambda)$ with Fourier series $f = \sum_{k\in\Z}
\widehat{f}(k) \varphi_k$, where $\varphi_k(x) = \exp(2\pi i k x)$.

Let us set $\theta = 2\pi\alpha \in \T$ and $\theta_0 = 2\pi\alpha_0 \in \T$.
One computes that
\[
    \inpr{\K f}{f} = \int_\X f\circ T\, \bar{f}\,d\lambda
    = \sum_{k\in\Z} e^{i k \theta}\, |\widehat{f}(k)|^2,
\]
and similarly for~$\K_0 = \K_{T_0}$. This computation can be extended to
polynomials of $\K$ and of $\K_0$ straightforwardly, and then one obtains for the
spectral measures that
\begin{equation}
    \label{eq:RotationSpectralMeasure}
    \mu_f = \sum_{k\in\Z} |\widehat{f}(k)|^2 \, \delta_{k\theta}
    \qquad \text{and} \qquad
    \mu^0_f = \sum_{k\in\Z} |\widehat{f}(k)|^2 \, \delta_{k \theta_0}.
\end{equation}
Note that the two measures carry the same nonnegative weights, placed at the points $k\theta$
and $k\theta_0$ of $\T$, respectively. This enables the following bound.

\begin{prop}
\label{prop:rotation_W1_linear}
    Let $f \in C^s(\X)$ with $s>1$. Then there is a $C_f > 0$ such that
    \[
        W_1(\mu_f, \mu^0_f) \leq C_f\, \ep .
    \]
\end{prop}

\begin{proof}
    For any $k \in \Z$ and $\varphi \in \lip(\T)$ it holds that
    \[
        \left| \varphi(k\theta) - \varphi(k\theta_0) \right|
        \leq d_{\T}(k\theta, k\theta_0)
        \leq 2 \pi |k|\, |\alpha - \alpha_0| = 2 \pi |k|\, \ep .
    \]
    Since $\mu_f$ and $\mu^0_f$ carry the same nonnegative weights $|\widehat f(k)|^2$, with
    $\sum_k |\widehat f(k)|^2 = \|f\|^2 < \infty$, 
    the Kantorovich--Rubinstein duality formulation~\eqref{eq:W1Kantorovich} yields
    \[
    W_1(\mu_f, \mu^0_f)
    = \sup_{\varphi \in \lip(\T)} \sum_{k \in \Z} |\widehat{f}(k)|^2 \left( \varphi(k\theta) - \varphi(k\theta_0) \right)
    \leq 2 \pi \ep \sum_{k \in \Z} |k| \, |\widehat{f}(k)|^2 .
    \]
    Since $f \in C^s(\X)$ with $s > 1$, its Fourier coefficients satisfy
    $\smash{\big|\widehat{f}(k)\big| \leq C |k|^{-s}}$ for $k \neq 0$, for some $C > 0$. 
    As $2s-1 > 1$, we have
    \[
    2 \pi \sum_{k \in \Z} |k| \, |\widehat{f}(k)|^2
    \leq 2 \pi C^2 \sum_{k \neq 0} | k |^{1-2s} = C_f < \infty, 
    \]
    and hence $W_1(\mu_f, \mu^0_f) \leq C_f\, \ep$.
\end{proof}

Hence sufficient smoothness of the observable $f$ bounds the $W_1$ 
distance of the spectral measures $\mu_f$ and ${\mu}^0_f$ linearly in~$\ep = |\alpha - \alpha_0|$.
For the difference of their Fourier coefficients we can show the same (here with slightly less regularity of the observables): 
Let $f\in H^1(\X,\lambda)$, 
where $H^1$ denotes the usual Sobolev space of weakly differentiable $L^2$ functions.
Using the Cauchy--Schwarz inequality, the fundamental theorem of calculus, and Jensen's inequality we obtain that
\begin{equation}
    \label{eq:RotationSpectralMeasureFourierDiff}
    \begin{aligned}
    \left| \widehat{\mu}_f(k) - \widehat{\mu}^0_f(k) \right| 
    &= \Big| \inpr{\K^{-k} f - \K_0^{-k} f}{f} \Big| \le \left\| f\big(\cdot - \,k(\alpha-\alpha_0)\big) - f \right\| \|f\| \\
    &\leq \big|k (\alpha - \alpha_0) \big|\, \|f'\| \|f\| = C \ep |k|,
\end{aligned}
\end{equation}
where $\|\cdot\|$ denotes the $L^2$ norm. \Cref{prop:rotation_W1_linear} and~\eqref{eq:RotationSpectralMeasureFourierDiff} together show that a simple dynamical perturbation can lead at the same time to $d_*\big(\mu_f, \mu_f^0\big) = \mathcal{O}(\ep)$ and~$W_1\big(\mu_f, \mu_f^0\big) = \mathcal{O}(\ep)$.

We note that both measures in \eqref{eq:RotationSpectralMeasure} are
governed by a single function\footnote{One can see that 
$G(2\pi\beta) = \int_\X f(x-\beta)\overline{f(x)}\,dx$ is the
autocorrelation of $f$ at shift $\beta$.}
\begin{equation*}
    G(\vartheta) = \sum_{\ell \in \Z} w_\ell\, e^{-i\ell \vartheta},
    \qquad \vartheta \in \T,
\end{equation*}
where $w_\ell = |\widehat f(\ell)|^2$, and equation
\eqref{eq:RotationSpectralMeasure} reads
\begin{equation}
    \label{eq:Fourier_is_G}
    \widehat{\mu}_f(k) = G(k\theta) \qquad \text{and} \qquad
    \widehat{\mu}^0_f(k) = G(k\theta_0), \qquad k \in \Z .
\end{equation}
The summability $\sum_\ell |\ell|\,|w_\ell| < \infty$ used in 
the proof of \Cref{prop:rotation_W1_linear} makes $G$
continuously differentiable, with $G'(\vartheta) = -i \sum_\ell \ell\, w_\ell\,
e^{-i\ell\vartheta}$. We will now show that for $d_*$ and $W_1$ to be bilipschitz equivalent 
on the family of pairs $\{(\mu_f, \mu^0_f) : |\alpha - \alpha_0| < \ep_2\}$ for some $\ep_2 > 0$,
it suffices to assume that $G'(2 \pi \alpha_0) \neq 0$.

\begin{cor}
\label{cor:rotation_W1_d1_comparable}
    Let $f \in C^s(\X)$ with $s>1$, and let $\alpha_0 \in \R$ be such that
    $G'(2 \pi \alpha_0) \neq 0$. Then there are
    $C, \ep_2 > 0$, depending on $f$ and $\alpha_0$, such that for every
    $\alpha$ with $\ep = |\alpha - \alpha_0| < \ep_2$,
    \[
        d_*(\mu_f, \mu^0_f)
        \ \le\ W_1(\mu_f, \mu^0_f)
        \ \le\ C\, d_*(\mu_f, \mu^0_f) ,
    \]
    and both quantities are of order~$\ep$.
\end{cor}

\begin{proof}
    The first inequality is \Cref{rem:main1_scaled}, and
    \Cref{prop:rotation_W1_linear} gives $W_1(\mu_f,\mu^0_f) \le C_f\,\ep$.
    For the lower bound on $d_*$ we use the coefficient
    $k = 1$: by \eqref{eq:Fourier_is_G}, with $\theta = 2 \pi \alpha$, 
    $\theta_0 = 2 \pi \alpha_0$ and $\delta = \theta - \theta_0$,
    \[
        \widehat{\mu}_f(1) - \widehat{\mu}^0_f(1)
        = G(\theta_0+\delta) - G(\theta_0)
        = \int_{\theta_0}^{\theta_0+\delta} G'(\vartheta)\,d\vartheta .
    \]
    As $f \in C^s$ with $s>1$ we have $\sum_\ell |\ell|\,|w_\ell| < \infty$,
    so $G \in C^1(\T)$; since $G'(\theta_0) \neq 0$, there is $\ep_2>0$ with
    $|G'(\vartheta) - G'(\theta_0)| \le \frac12 |G'(\theta_0)|$ for
    $d_\T(\vartheta,\theta_0) \le 2\pi\ep_2$, whence for $\ep < \ep_2$
    \[
        d_*(\mu_f,\mu^0_f)
        \ \ge\ \big| \widehat{\mu}_f(1) - \widehat{\mu}^0_f(1) \big|
        \ \ge\ \tfrac12 |G'(\theta_0)|\,|\delta|
        \ =\ \pi |G'(\theta_0)|\, \ep .
    \]
    The claim follows with $C = C_f/(\pi |G'(\theta_0)|)$.
\end{proof}

\begin{remark}
    In special cases, the linear-in-$k$ and linear-in-$\ep$ bound~\eqref{eq:momdiff_assump_linear} on the Fourier coefficients' differences might not be the best description. As a simple example, consider for $\alpha_0, \alpha = \alpha_0+\ep\in \R$, $\ep > 0$, the rigid rotations $Tx = x+ \alpha \pmod 1$, $T_0x = x+\alpha_0 \pmod 1$, and consider the observable $f(x) = \sqrt{2} \cos(2 \pi x)$. Then $f(T^k(x)) = \sqrt{2}\cos(2\pi (x+ \alpha k))$ and the Fourier coefficients of the spectral measure $\mu_f$ associated to $f$ are given by 
    \[
    \widehat{\mu}_{f}(k) = \cos(2\pi \alpha k) \quad\text{and}\quad \widehat{\mu}^0_{f}(k) = \cos(2\pi \alpha_0 k).
    \]
    Observe that
    \begin{enumerate}
    \item[(i)] for $\alpha_0\notin\frac12\Z$ and fixed $k$ with $\sin(2\pi k\alpha_0)\neq0$, we get
      $|\widehat{\mu}_{f}(k)-\widehat{\mu}^0_{f}(k)| = 2\pi |k| \ep\, | \sin(2\pi k \alpha_0) | + \mathcal{O}(k^2\ep^2)$
      as $\ep\to0$, using Taylor expansion;
    \item[(ii)] for $\alpha_0\in\frac12\Z$, we get
      $|\widehat{\mu}_{f}(k)-\widehat{\mu}^0_{f}(k)| = 2\sin^2(\pi k \ep) \leq 2\pi^2k^2 \ep^2$ for all $k$.
    \end{enumerate}
    Hence, for fixed $k$, we have
    $|\widehat{\mu}_{f}(k)-\widehat{\mu}^0_{f}(k)| = \mathcal{O}(\ep k)$ in the first, and
    $|\widehat{\mu}_{f}(k)-\widehat{\mu}^0_{f}(k)| = \mathcal{O}(\ep^2 k^2)$ in the second case.

    Note however that in both cases
    we have $\smash{ W_1(\mu_f, \mu_f^0)= \mathcal{O}(\ep) }$, since the measures $\mu_f$ and $\smash{ \mu_f^0 }$ carry mass $\frac12$ at each of $\pm 2 \pi \alpha$ and $\pm 2 \pi \alpha_0$, respectively, 
    so transporting one to the other gives $W_1(\mu_f, \mu_f^0) \leq d_\T(2 \pi \alpha, 2 \pi \alpha_0) \leq 2 \pi \ep$.
    Moreover, the above Fourier coefficient comparison
    does \emph{not} imply an order difference for $d_*$.
    In case (ii), taking $k = \lfloor 1 / (2 \ep) \rfloor$ yields $k \ep \in (\frac12 - \ep, \frac12]$ and hence $\sin^2(\pi k \ep) \geq \frac12$ for $\ep < \frac14$; therefore, 
    $d_*(\mu_f, \mu^0_f) \geq 2 \sin^2(\pi k \ep) / k \geq 2 \ep$. In case (i), already $k=1$ gives
    $d_*(\mu_f, \mu^0_f) \geq |\widehat{\mu}_{f}(1)-\widehat{\mu}^0_{f}(1)| \geq \pi|\sin(2\pi\alpha_0)|\,\ep$ for $\ep$ small enough.
    Hence the order $\mathcal{O}(\ep)$ is sharp for $d_*$ in both cases (as $d_* \leq W_1$ by \Cref{main1}).
\end{remark}

\subsection{Arbitrary $W_1$-rate between $\sqrt{\ep_n}$ and $\ep_n$}
\label{ssec:arbitrary_rate}

In this section we explore how the smoothness of observables
affects the convergence rate in Wasserstein distance. We focus on pure-point spectral measures.

We continue to consider $\X = \R/\Z$ identified with $[0, 1)$, with Lebesgue measure $\lambda$, and use the arc-length distance $d_\T$ on $\T = \R/(2\pi\Z)$.
Let $f \in L^2(\X,\lambda)$ with $f(x) = \sum_{k\in\Z} \widehat{f}(k) e^{2\pi i k x}$, and consider the rigid
rotation $T_\alpha: x \mapsto x + \alpha \pmod 1$, $\alpha \in \R$, which induces a unitary Koopman operator on $L^2(\X,\lambda)$ with pure-point spectrum. Set $\theta = 2 \pi \alpha \in \T$. The spectral measure associated with $f$ is
\[
    \mu_{f} = \sum_{k\in\Z} |\widehat{f}(k)|^2 \delta_{k\theta}.
\]
We consider a real-valued sequence $\alpha_n \to \alpha$, with approximation error
$\ep_n = |\alpha-\alpha_n|$, 
and write
\[
    \mu_{f}^n = \sum_{k\in\Z} |\widehat{f}(k)|^2 \delta_{k\theta_n}, \qquad \text{where } \theta_n = 2\pi \alpha_n.
\]
If $\alpha_n = \frac{p_n}{q_n}\in \Q$, the spectral measure $\mu_f^n$ is supported on the finite set 
$\{\frac{2 \pi j}{q_n} : j = 0, \ldots, q_n - 1 \}$.

By \Cref{prop:rotation_W1_linear}, for $f\in C^s(\X)$ with $s>1$ the Wasserstein distance satisfies $W_1(\mu_f, \mu_f^n) = \mathcal{O}(\ep_n)$. Here we show that with lower regularity, convergence can be significantly slower.

\begin{theorem}
\label{thm:W1_eps_s}
    Let $\alpha \in \R\setminus \Q$ be a badly approximable 
    number\footnote{A number $\alpha$ is badly approximable if it has bounded partial quotients. 
    Equivalently, there exists $\tilde c>0$ such that $|\alpha - p/q| \geq \tilde c/q^2$ for all rationals~$p/q$. 
    The $n$-th convergent of the continued fraction expansion of $\alpha$ is 
    \[\alpha_n = \frac{p_n}{q_n} = a_0 + \cfrac{1}{a_1 + \cfrac{1}{\ddots + \frac{1}{a_n}}}.\] 
    Convergents are the best rational approximations to $\alpha$, 
    i.e. $|\alpha - p_n/q_n| \leq |\alpha - p/q|$ for any $p/q \in \Q$ with $0 <q\leq q_n$, 
    see also~\cite[Ex.~3.1.5]{einsiedlerward2011}.}
    with continued fraction convergents $\alpha_n = p_n/q_n$, 
    and let $\ep_n = |\alpha-\alpha_n|$. For $n \in \N$ and $h \in L^2(\X,\lambda)$ we
    denote by $\mu_h$ and $\mu^n_h$ the spectral measures of the rotations by $\alpha$ and $\alpha_n$ associated with $h$.
    Then, for any $s \in (\frac12, 1)$, there exists a real-valued function $f \in L^2(\X,\lambda)$ and $C_1, C_2 > 0$ such that
    \[
        C_1 \ep_n^s \leq W_1(\mu_f, \mu_f^n) \leq C_2 \ep_n^s \log (1 / \ep_n),
    \]
    for all $n \in \N$.
\end{theorem}

\begin{remark}
The above assertion also implies $C_1 \ep_n^s \leq W_1(\mu_f, \mu_f^n) \leq C_2 \ep_n^{s'}$,
for an arbitrary $s' < s$ (where $C_2$ now additionally depends on $s'$, but $f$ and $C_1$ do not). 
\end{remark}

Before proving the theorem, we state the following analysis lemma without proof:
\begin{lemma}\label{lem:sumks-bound}
    For $s < 1$ there exist $c_s, C_s > 0$ such that, for all $r \in \N$,
    \[c_s r^{2-2s} \leq \sum_{k=1}^r k^{1-2s} \leq C_s r^{2-2s}.\]
\end{lemma}

\begin{proof}[Proof of \Cref{thm:W1_eps_s}]
Fix $s \in (\frac12, 1)$, and define the function 
$f(x) = \sum_{k \in \Z} \widehat f(k) e^{2 \pi i k x}$ by its Fourier coefficients $\widehat f(0) = 0$
and $\smash{ \widehat{f}(k) = |k|^{-s} }$ for~$k \neq 0$. Then $f$ is real-valued since $\widehat f(k) = \widehat f(-k)$, 
and $f \in L^2(\X,\lambda)$ as~$2s > 1$. 
We note that $q_n \geq 2$ for all $n \geq 2$. We first prove both bounds for $n\ge2$ and handle the
remaining case $n=1$ at the very end of the proof.

Fix $n \in \N \setminus \{1\}$, and let $\Lambda_n = \{2\pi j / q_n\}_{j=0}^{q_n-1} \subset \T$ be the uniform $q_n$-point grid. 
Define $\phi\colon \T \to \R$ as the arc-length distance to this grid, 
\[
    \phi(\theta) = \min_{\zeta \in \Lambda_n} d_{\T}(\theta, \zeta).
\]
By definition, $\phi \geq 0$, $\phi(\theta) = 0$ for $\theta \in \Lambda_n$, and $\phi$ is 1-Lipschitz.
Since $k\theta_n = 2\pi k p_n/q_n \in \Lambda_n$, the support of $\mu_f^n$ is contained in $\Lambda_n$, and hence $\int \phi \, d\mu_f^n = 0$.
 Using the definition of $\mu_f$, we get
\begin{align*}
    W_1(\mu_f, \mu_f^n) &= \sup_{g \in \lip(\T)} \left| \int g \, d\mu_f - \int g \, d\mu_f^n \right|  \\
    &\geq \left| \int \phi \, d\mu_f - 0 \right| = \int \phi \, d\mu_f 
    = \sum_{k \in \Z} |\widehat{f}(k)|^2 \phi(k\theta)
    = 2 \sum_{k=1}^\infty \frac{1}{k^{2s}} \phi(k\theta),
\end{align*}
where the last equality uses the symmetry $\phi(\theta) = \phi(-\theta)$.

Next, we consider the truncation of this sum to its first $M = \lfloor q_n/2 \rfloor$ terms.
We write $\alpha = \alpha_n + \delta_n = \frac{p_n}{q_n} + \delta_n$, where $|\delta_n| = \ep_n < 1 / q_n^2$ (as the $\alpha_n$ are the convergents of $\alpha$). 
For $1 \leq k \leq M$, it holds that $|k\delta_n| < (q_n/2) (1/q_n^2) = 1/(2q_n)$, 
so the distance between $k \theta$ and $\Lambda_n$ is exactly $2 \pi k \ep_n$. 
Hence, with $c_s > 0$ from \Cref{lem:sumks-bound} we have
\begin{align*}
    W_1(\mu_f, \mu_f^n) &\geq 2 \sum_{k=1}^M \frac{1}{k^{2s}} \phi(k \theta)
     = 2 \sum_{k=1}^M \frac{1}{k^{2s}} 2\pi k \ep_n
    = 4\pi \ep_n \sum_{k=1}^M k^{1-2s} \geq 4 \pi \ep_n c_s M^{2-2s}.
\end{align*}
As $\alpha$ is badly approximable, we have $\ep_n > \tilde c / q_n^2$ 
for some $\tilde c > 0$, and using $M > q_n / 4$ we obtain

\[
    W_1(\mu_f, \mu_f^n) \geq \frac{4 \pi c_s}{4^{2-2s}} \cdot \ep_n  q_n^{2-2s} 
    \geq \frac{4 \pi c_s \tilde c^{1-s}}{4^{2-2s}} \cdot \ep_n \ep_n^{s-1} = C_1 \ep_n^s,
\]
with  $C_1 > 0$ only depending on $s$ and $\alpha$.

To establish the upper bound, we recall from \eqref{eq:W1CDF} that $W_1(\mu,\nu)$ can alternatively be expressed via the CDFs of the measures $\mu$ and $\nu$:
\[
    W_1(\mu, \nu) = 2 \pi \inf_{c \in \R} \int_0^1 |F_\mu(x) - F_\nu(x) - c| \, dx 
    \leq 2 \pi \| F_\mu - F_\nu \|_1,
\]
where $F_\mu(x) = \mu([0, 2 \pi x))$ and $F_\nu(x) = \nu([0, 2 \pi x))$ use the normalized
angular coordinate $x \in [0, 1)$ on $\T$. We split the spectral measures as 
\[
\mu_f = \mu_{1} + \mu_{2}~, \text{ with }
    \mu_{1} = \sum_{1 \le |k| \le q_n} |\widehat{f}(k)|^2 \delta_{k \theta}, \text{ and } \mu_{2} = \sum_{|k| > q_n} |\widehat{f}(k)|^2 \delta_{k \theta}, 
\]
and analogously for $\mu_f^n = \mu_{1}^n + \mu_{2}^n$. 
By construction, $\mu_1-\mu_1^n, \mu_2 - \mu_2^n \in \MM_0(\T)$. Since $W_1$ can be identified with a norm on $\MM_0(\T)$, we have by the triangle inequality that 
\begin{equation}\label{eq:W1_le_sum}
    W_1(\mu_f, \mu_f^n) 
    \leq W_1(\mu_1,\mu_1^n) + W_1(\mu_2,\mu_2^n)
    \leq W_1(\mu_1,\mu_1^n)
    + 2 \pi\| F_{\mu_{2}} - F_{\mu^n_{2}} \|_1.
\end{equation}
We now proceed to bound the two terms on the right separately. 

\paragraph{Bound for $|k| \le q_n$:}
The bound is obtained by an analogous computation to that in the proof of \Cref{prop:rotation_W1_linear}. Recall that $\widehat{f}(k) = |k|^{-s}$, $\theta = 2\pi\alpha$, $\theta_n = 2\pi \alpha_n$, thus $d_{\T}(k\theta,k\theta_n) \le 2\pi|k|\ep_n$. It follows with \Cref{lem:sumks-bound} that
\begin{equation}\label{eq:lower}
    W_1(\mu_1,\mu_1^n) 
    \le \sum_{1\le|k|\le q_n} |\widehat{f}(k)|^2 d_{\T}(k\theta,k\theta_n) 
    \le \sum_{1\le|k|\le q_n} |k|^{-2s}\, 2\pi|k|\ep_n \le 4\pi C_s \ep_n q_n^{2-2s}.
\end{equation}

\paragraph{Bound for $|k| > q_n$:}
We bound $\| F_{\mu_{2}} - F_{\mu^n_{2}} \|_1$ by comparing both CDFs to the linear function $L(x) = S x$ with 
$S = \sum_{|k|>q_n} |\widehat{f}(k)|^2$ and using
$\| F_{\mu_{2}} - F_{\mu^n_{2}} \|_1 \leq 
\| F_{\mu_{2}} - L \|_1 + \| F_{\mu^n_{2}} - L \|_1$.

Writing $w_k = |\widehat f(k)|^2 = k^{-2s}$ and $S^\pm = \sum_{k > q_n} w_k = S/2$,
we split $F_{\mu_2} = F^+ + F^-$ and $L = L^+ + L^-$ according to the sign of the
index, where $L^\pm(x) = S^\pm x$ and
\[
F^{+}(x) = \sum_{k>q_n} w_k \mathbf 1_{[0,x)}(\{k\alpha\}),
\qquad
F^{-}(x) = \sum_{k>q_n} w_k \mathbf 1_{[0,x)}(\{-k\alpha\}),
\]
so that $\|F_{\mu_2} - L\|_1 \le \|F^+ - L^+\|_1 + \|F^- - L^-\|_1$.
We treat $F^+$ in detail; the argument for $F^-$ is identical up to the
reflection noted below.

With $g_k(x) = \mathbf 1_{[0,x)}(x_k) - x$ and $x_k = \{k\alpha\}$ for $k \neq 0$, we have
$F^+(x) - L^+(x) = \sum_{k=q_n+1}^\infty w_k g_k(x)$. Denoting
$E_k(x) = \sum_{j=1}^k g_j(x)$, we have $g_k = E_k - E_{k-1}$ and hence, by Abel
summation,
\[
F^{+}(x) - L^{+}(x)
= - w_{q_n+1} E_{q_n}(x) + \sum_{k=q_n+1}^\infty (w_k - w_{k+1}) E_k(x).
\]
We note that $\|E_k\|_\infty = k D_k^*(\{x_1, \ldots, x_k\})$,
where $D_k^*$ denotes the star discrepancy (see \Cref{def:discrepancy} in \Cref{app:weighted}). 
By \Cref{thm:logbound} 
and the fact that $D_k^* \leq D_k$, there exists a constant $c > 0$ independent of $q_n$, 
such that $k D_k^*(\{x_1, \ldots x_k\}) \leq c \log k$ for $k \geq 2$. Thus, 
\[
\|F^+ - L^+\|_1 \le \|F^+ - L^+\|_\infty
\le c \left( w_{q_n+1} \log q_n + \sum_{k=q_n+1}^\infty (w_k - w_{k+1}) \log k \right).
\]
For the first term, $w_{q_n+1} \log q_n = (q_n+1)^{-2s} \log q_n \le q_n^{-2s} \log q_n$. 
For the second term, a simple application of the Mean Value Theorem gives 
$w_k - w_{k+1} = k^{-2s} - (k+1)^{-2s} \le 2s \, k^{-2s-1}$. 
Because $x \mapsto x^{-2s-1} \log x$ is decreasing for $x \ge q_n \ge 2$, we can bound the series by an integral:
\[
\sum_{k=q_n+1}^\infty (w_k - w_{k+1}) \log k \le 2s \int_{q_n}^\infty x^{-2s-1} \log x \, dx = q_n^{-2s} \log q_n + \frac{q_n^{-2s}}{2s},
\]
which yields $\| F^+ - L^+\|_1 \leq C' q_n^{-2s} \log q_n$ for some $C' > 0$ only depending on $s$ and $\alpha$.

For $F^-$, it is straightforward to check that 
$D_k(\{x_1, \ldots, x_k\}) = D_k(\{x_{-1}, \ldots, x_{-k}\})$, 
and with $D_k^* \le D_k$ and \Cref{thm:logbound} we get the same bound
$k D_k^* \le c \log k$ for $k \geq 2$. Therefore we get the very same estimate
$\|F^- - L^-\|_1 \le C' q_n^{-2s}\log q_n$ and thus
$\|F_{\mu_2} - L\|_1 \le 2 C' q_n^{-2s} \log q_n$.

The analogous bound for $\|F_{\mu^n_{2}} - L \|_1$ follows in a similar way
but the periodicity of the sequence $(\{j\alpha_n\})_j$ forces a slight adaptation 
as \Cref{thm:logbound} no longer applies for $k > q_n$.
Writing $\smash{ E^n_k(x) = \sum_{j=1}^k g_j^n(x) }$ with $\smash{ g_j^n(x) = \mathbf{1}_{[0, x)}(\{j \alpha_n\}) - x }$, periodicity
gives $\smash{ E^n_{k}=a\,E^n_{q_n}+E^n_b }$ for $k=aq_n+b$ with $0\le b<q_n$. As
$\smash{ \{j\alpha_n\}_{j=1}^{q_n} }$ runs through the grid $\{l/q_n\}_{l=0}^{q_n-1}$,
we have $E^n_{q_n}(x)=\lceil q_nx\rceil-q_nx$ and hence $\|E^n_{q_n}\|_\infty\leq1$,
while $E^n_0 = 0$ and, for $1\le b<q_n$, $\|E^n_b\|_\infty=bD^*_b\big(\{j\alpha_n\}_{j=1}^{b}\big)\le C(1+\log b)$ by
\Cref{thm:logbound} and $D^*_b\le D_b$. Therefore
\[
  \|E^n_k\|_\infty\ \le\ \frac{k}{q_n}+C(1+\log q_n)\leq \frac{k}{q_n}+ \tilde C \log q_n \qquad (k> q_n),
\]
where $C > 0$ is the constant from \Cref{thm:logbound} and the second inequality uses $q_n \geq 2$.
The rest of the argument is analogous (including application to positive and negative indices), yielding 
$\|F_{\mu^n_{2}}-L\|_1\le C''\,q_n^{-2s}\log q_n$ for some $C'' > 0$.
Putting these together, we obtain
\begin{equation}\label{eq:higher}
\|F_{\mu_2} - F_{\mu_2^n}\|_1 \le (2C' + C'') q_n^{-2s} \log q_n .
\end{equation}
Finally, combining \eqref{eq:W1_le_sum}, \eqref{eq:lower} and \eqref{eq:higher},
and using that $\tilde{c} q_n^{-2} \le \ep_n \le q_n^{-2}$ for some $\tilde{c} > 0$ (as $\alpha$ is badly approximable) and 
hence $q_n^{-2s} \leq \tilde c^{-s} \ep_n^s$, we have
  $$W_1(\mu_f, \mu_f^n) \le 2 \pi (2 C_s \ep_n q_n^{2-2s} + (2C' + C'') q_n^{-2s} \log q_n) 
  \leq C_2 \ep_n^s \log (1/\ep_n)$$
for suitable $C_2 > 0$. 

It only remains to consider the case $n=1$. Since $\alpha$ is irrational,
$0<\ep_n<1$, so $\ep_n^s>0$ and $\ep_n^s\log(1/\ep_n)>0$. 
Clearly $\mu_f\neq\mu_f^n$, as $\mu_f^n$ is supported on
$2\pi\Q \cap [0, 2\pi)$, whereas $\mu_f$ gives zero mass to this set, 
since $k\theta\notin 2\pi\Q$ for all $k\neq0$. 
Hence $0<W_1(\mu_f,\mu_f^n)\le\pi\|f\|^2<\infty$. 
Decreasing $C_1$ and increasing $C_2$ if
necessary, the bounds hold for all $n\in\N$.
\end{proof}

\subsection{Linear bounds on the moment differences}
\label{ssec:momdiff}

We first state a well-known analysis result:

\begin{lemma} \label{lem:func_props}
Let $s \in (\frac12, 1)$, and let $F \colon \R \to \C$ be given by its Fourier series
\[
    F(x) = \sum_{\ell \neq 0} |\ell|^{-2s} e^{2\pi i \ell x} 
    = 2 \sum_{\ell = 1}^\infty \ell^{-2s} \cos (2 \pi \ell x).
\]
Then 
\begin{enumerate}[(i)]
    \item $F$ is continuous and periodic on $\R$, $F(x+1) = F(x)$; 
    \item on any closed interval $I$ with $I \cap \Z = \emptyset$, $F$ is continuously differentiable: $F \in C^1(I)$;
    \item the zeros of the derivative $F'$ (on $\R \setminus \Z$) are exactly $\frac{1}{2} + \Z$;
    \item there exists $C > 0$, such that 
    $|F'(x)| \leq C (\operatorname{dist}(x, \Z))^{2s-2}$ for all $x \in \R\setminus\Z$.
        \item there exists $C' > 0$ such that $|F(x+h) - F(x)| \leq C' |h|^{2s-1}$ for all $x, h \in \R$.
\end{enumerate}
\end{lemma}

\begin{proof}
\begin{enumerate}[(i)]
    \item Since $s > \frac12$, the series $\sum_{\ell = 1}^\infty \ell^{-2s}$ converges absolutely, so that $F$ is continuous on $\R$, and its $1$-periodicity
    is immediate from the definition.
    
    \item We can differentiate the series $F(x)$ formally:
\begin{equation}\label{eq:Ftilde}
\tilde{F}(x) = - 4 \pi \sum_{\ell=1}^\infty \ell^{1-2s} \sin(2\pi \ell x).
\end{equation}
From classical results on trigonometric series (see, e.g., \cite[Ch.I, {Theorem~2.6}]{Zyg}),
the series converges uniformly on any closed interval $I \subset (0, 1)$, and hence by periodicity on any closed interval disjoint from $\Z$. Consequently, $F \in C^1(I)$ on any such interval $I$, with $F'(x) = \tilde F(x)$ for any $x \in \R\setminus\Z$.

\item From \eqref{eq:Ftilde}, we have that $F'(\frac12) = 0$, and $F'(\frac12 + x) = -F'(\frac12 - x)$ for $x \in (0, \tfrac12)$. By \cite[Ch.V, p.185, paragraph after Theorem~1.14]{Zyg}, 
such series of sines is nonzero on $(0, \frac12)$, which uses that the sequence of 
its coefficients $a_\ell = \ell^{1-2s}$ is convex\footnote{A sequence $(a_n)_{n\in\N}$ is called \emph{convex} if $(a_n - a_{n+1}) - (a_{n+1} - a_{n+2}) \geq 0$ for all $n \in \N$.}. By periodicity, it follows that the zeros of $F'$ are exactly $\frac{1}{2} + \Z$.

\item Since $s \in (\frac12, 1)$, the coefficients $a_\ell = |\ell|^{1-2s}$ satisfy the condition for the standard estimate on trigonometric series near a singularity (see \cite[Ch.V, Theorem~2.6]{Zyg}), yielding $|F'(x)| \leq C |x|^{2s-2}$ for $x \in (0, \frac12)$. The statement
for any $x \in \R\setminus\Z$ follows by periodicity and the symmetry $|F'(\frac12+x)| = |F'(\frac12-x)|$.

\item Since $|e^{2\pi i \ell h} - 1| \leq \min\{2, 2\pi |\ell| |h|\}$, we have
$|F(x+h) - F(x)| \leq 2\sum_{\ell \geq 1} \ell^{-2s} \min\{2, 2\pi \ell |h|\}$.
If $|h| \geq 1$, this is at most $2F(0) \leq 2F(0)\,|h|^{2s-1}$.
If $0 < |h| < 1$, let $r = \lfloor 1/|h| \rfloor \geq 1$, so that $\frac{1}{2|h|} < r \leq \frac{1}{|h|}$.
We bound the first $r$ terms of the sum by \Cref{lem:sumks-bound} as
\[
4\pi |h| \sum_{\ell=1}^{r} \ell^{1-2s} \leq 4\pi C_s |h|\, r^{2-2s} \leq 4\pi C_s |h|^{2s-1},
\]
and the remainder as
\[
4 \sum_{\ell > r} \ell^{-2s} \leq 4\int_r^\infty x^{-2s}\,dx = \frac{4\, r^{1-2s}}{2s-1} \leq \frac{4\cdot 2^{2s-1}}{2s-1} |h|^{2s-1}.
\]
Adding both parts gives the claim, with 
$C' = \max\{2 F(0), 4 (\pi C_s + 2^{2s-1}/(2s-1))\}$.\qedhere
\end{enumerate}
\end{proof}

We continue to work in the setting of \Cref{ssec:arbitrary_rate}. In particular, $\mu_f$ and $\mu^n_f$ are the spectral measures of $T$ and $T_n$ associated to~$f$, respectively. We also emphasize that it is the very same function $f$ for which we prove the statements of \Cref{thm:W1_eps_s,thm:coeff_eps_rate}.

\begin{theorem}
\label{thm:coeff_eps_rate}
Let $s \in (\frac12, 1)$ and $\alpha \in \R \setminus \Q$.
Then there exists an $f \in L^2(\X,\lambda)$, such
that for all $k \in \Z\setminus \{0\}$ there are $c_k, C_k > 0$, 
so that for all $n$,
\begin{equation*}
c_k \ep_n  \leq | \widehat \mu_f(k) - \widehat \mu_f^n (k)| \leq C_k \ep_n,
\end{equation*}
where, as before, $\ep_n = | \alpha_n - \alpha |$ denotes
the distance between $\alpha$ and its $n$-th convergent. 
Moreover, if $\alpha$ is badly approximable, the upper-bound constant $C_k$ satisfies
\begin{equation*}
C_k \leq A |k|^{3-2s} \qquad \text{for all } k \in \Z \setminus \{0\},
\end{equation*}
where $A > 0$ is a constant independent of $k$.
\end{theorem}

\begin{proof}
Fix $s \in (\frac12, 1)$ and $\alpha \in \R \setminus \Q$, 
and define $f \in L^2(\X,\lambda)$ by $f(x) = \sum_{\ell \neq 0} \widehat f(\ell) e^{2 \pi i \ell x}$ with $\smash{ \widehat f(\ell) = |\ell|^{-s} }$ for $\ell \neq 0$. 
Fixing $k \neq 0$ and writing $x_0 = k \alpha$ and $\delta = k (\alpha_n - \alpha)$, we calculate that
\begin{align*}
| \widehat \mu_f(k) - \widehat \mu_f^n(k)|
&= \left| \sum_{\ell \neq 0} |\ell|^{-2s} \left( e^{2\pi i \ell k \alpha_n}   - e^{2\pi i \ell k \alpha} \right) \right| \\
&= \left| \sum_{\ell \neq 0} |\ell|^{-2s} \left( e^{2\pi i \ell (k \alpha + k(\alpha_n - \alpha))}   - e^{2\pi i \ell (k \alpha)} \right) \right| \\
&= | F(x_0 + \delta) - F(x_0) |,
\end{align*}
with $F$ from \Cref{lem:func_props}. The scaling of this quantity as $n \to \infty$ depends on the regularity of the function $F$ near $x_0$. 

Since $\alpha$ is irrational and $k \neq 0$, we have $x_0 = k\alpha \notin \Z$, 
so there exists a closed interval $I_k$ with $x_0 \in \operatorname{int}(I_k)$ 
such that $I_k \cap \Z = \emptyset$. Thus $F \in C^1(I_k)$ by \Cref{lem:func_props}(ii), and hence 
\[
M_k = \sup_{x \in I_k} |F'(x)| < \infty.
\]
Since $|\delta| = |k(\alpha_n - \alpha)| = |k| \ep_n \to 0$ as $n \to \infty$, there exists $N_k \in \N$ such that for all $n > N_k$ we have $x_0 + \delta \in I_k$ and
\[
    | \widehat \mu_f(k) - \widehat \mu_f^n (k)| 
    = |F(x_0 + \delta) - F(x_0)| 
    = \left| \int_{x_0}^{x_0+\delta} F'(x) \, dx \right| 
    \leq M_k |\delta| = M_k |k| \ep_n.
\]
The upper bound follows with $C_k = M_k |k|$.

If additionally $\alpha$ is badly approximable, there exists $c > 0$ such that
$|k\alpha - p| \geq c|k|^{-1}$ for all $k, p \in \Z$, $k \neq 0$, and hence
$d_k = \operatorname{dist}(x_0, \Z) \geq c|k|^{-1}$. Fix an arbitrary $n \in \N$ and recall
$|\delta| = |k|\ep_n$. We distinguish two cases:
\begin{itemize}
\item Case $|\delta| \leq d_k/2$. Every $x$ in the closed interval $J$ between $x_0$ and
$x_0+\delta$ satisfies $\operatorname{dist}(x,\Z) \geq d_k/2 \geq \frac{c}{2}|k|^{-1}$. Hence
$F \in C^1(J)$ by \Cref{lem:func_props}(ii), and by \Cref{lem:func_props}(iv) and $2s-2<0$,
\[
|F(x_0+\delta) - F(x_0)| \leq |\delta| \sup_{x\in J}|F'(x)|
\leq C\Big(\frac{c}{2}|k|^{-1}\Big)^{2s-2} |k|\ep_n
= C\Big(\frac{c}{2}\Big)^{2s-2} |k|^{3-2s}\ep_n .
\]
\item Case $|\delta| > d_k/2$. Then $|k|^2\ep_n = |k||\delta| > |k| d_k/2 \geq c/2$, and
\Cref{lem:func_props}(v) together with $2s-2<0$ gives
\[
|F(x_0+\delta) - F(x_0)| \leq C' (|k|\ep_n)^{2s-1}
= C' |k|^{3-2s}\ep_n \,(|k|^2\ep_n)^{2s-2}
\leq C' \Big(\frac{c}{2}\Big)^{2s-2} |k|^{3-2s}\ep_n .
\]
\end{itemize}
Thus, with $A = (c/2)^{2s-2}\max\{C, C'\}$, independent of $k$ and $n$, and $C_k = A |k|^{3-2s}$, we have 
\[
| \widehat \mu_f(k) - \widehat \mu_f^n (k)| \leq C_k\ep_n
\qquad \text{for all } n \in \N \text{ and } k \neq 0.
\]

To show the lower bound, we note that $x_0 \notin \Q$ and \Cref{lem:func_props}(iii)
imply $F'(x_0) \neq 0$. As $F$ is differentiable in a neighbourhood of $x_0$, we also have that 
$(F(x_0 + \gamma) - F(x_0))/\gamma \to F'(x_0)$ as $\gamma \to 0$, and hence
\[
| F(x_0 + \gamma) - F(x_0) | \geq \frac{1}{2} |\gamma| | F'(x_0) |
\]
for sufficiently small $\gamma$ (using $F'(x_0) \neq 0$).
In particular, for sufficiently large $n > \tilde N_k$ (and hence sufficiently small $\delta$), we get that
\[
| \widehat \mu_f(k) - \widehat \mu^n_f (k)| 
 = |F(x_0 + \delta) - F(x_0)| \geq \frac{1}{2} |F'(k \alpha)| |k| \ep_n.
\]
The lower bound is now proven with $c_k = \frac12 |F'(k \alpha)| |k|$. 

The assertion of the theorem is now established for all $n > n_k = \max(N_k, \tilde N_k)$. The bounds can be made to hold for all $n \in \N$, by absorbing the first $n_k$ terms into the constant. Let $S_k = \{\ep_n^{-1} | \widehat \mu_f(k) - \widehat \mu_f^n (k)| : n = 1, \ldots, n_k \}$.
For the upper bound, set $C_k = \max\{M_k |k|, \max S_k\}$ (if $\alpha$ is badly approximable this is not needed, since $C_k = A|k|^{3-2s}$ for all $n$).
For the lower bound, set $c_k = \min\{\frac12 |F'(k\alpha)| |k|, \min S_k\}$, where $\min S_k > 0$ as $\smash{ | \widehat \mu_f(k) - \widehat \mu_f^n (k)| = |F(k \alpha_n) - F(k \alpha)| \neq 0 }$ because $k \alpha$ is irrational while $k \alpha_n$ is rational, $F(x) = F(1-x)$, and $F$ is strictly monotone on $[0,\frac12]$; cf.~\Cref{lem:func_props}.
\end{proof}

For intuition, we note that the function $F$ in the above proof is not differentiable at 
the points in $\Z$ (where $F'$ is unbounded) and has critical points in $\frac12 + \Z$. 
The proof of the upper bound requires $x_0 = k \alpha$ 
to be away from the former, while the proof of the lower 
bound requires a positive distance to the latter exceptional points.

\begin{remark}
For simplicity, we shall write $\sim$ and $\lesssim$ to denote equality and inequality up to some multiplicative constant. For the setting in this section, with badly approximable $\alpha$, we have $| \widehat \mu_f(k) - \widehat \mu^n_f (k)| \lesssim \ep_n|k|^{3-2s}$, which implies
\begin{equation}
    \label{eq:dstar_circlerot_implied}
    d_*(\mu_f,\mu_f^n) \lesssim \ep_n^{1/(3-2s)}.
\end{equation}
To see this, let $t=3-2s \in (1,2)$ and apply the inequality $\min\{a,b\} \le a^{1-\theta}b^{\theta}$ for $\theta \in [0,1]$ with the choice $\theta=1/t$ to obtain
\[
\frac{\min\{2\|f\|^2,\tilde{c}_1 \ep_n |k|^t\}}{|k|} \le \tilde{c}_2 \ep_n^{1/t}.
\]
A supremum over $k$ yields \eqref{eq:dstar_circlerot_implied}.
This estimate is weaker than $\smash{ d_*(\mu_f,\mu_f^n) \le W_1(\mu_f,\mu_f^n)} \lesssim \ep_n^s\log(1/\ep_n)$ for~$1/2<s<1$. These upper bounds alone do not determine whether the two distances have different asymptotic orders for this circle-rotation family.
\end{remark}

\subsection{Realizing the gap by spectral measures of dynamical systems}
\label{ssec:realizing the gap}

Rigid circle rotations have discrete spectrum, yet the existence of the gap in the asymptotic behaviour of the two distances in \Cref{ssec:gap_exists} was shown by using a measure absolutely continuous with respect to the Lebesgue measure~$\lambda_{\T}$. To realize the gap as a spectral measure, we build a simple skew-product system that can have any fixed target $\mu \in \PP(\T)$ as spectral measure.

For a basic construction, let $\set{X} = [0,1) \times \T$ equipped with $m = \lambda_{[0,1]} \otimes \mu$ and consider the dynamical system $T(x,y) = (x+y/(2\pi) \bmod 1,y)$ and the observable $f(x,y) = e^{2\pi i x}$. Note that $T$ preserves~$m$. Since
\[
\inpr{\K^k f}{f} = \iint e^{2\pi i (x+ky/(2\pi))}e^{-2\pi i x}\,d\lambda_{[0,1]}(x)\,d\mu(y) = \int_{\T} e^{i k y}\,d\mu(y) = \widehat{\mu}(-k)
\]
and $\mu$ is a real measure, it follows that~$\mu_f = \mu$. To obtain a family $(T_{\eta})$ of mpts on a common measure space with spectral measure $\mu^{\eta}_{f} = \mu_{\eta}$, where the $\mu_{\eta}$ are the measures from \Cref{thm:lowerW1bound} for $0<\eta<\eta_0$, we transform the above construction such that it preserves the normalized Lebesgue measure~$\lambda_{[0,1]} \otimes \lambda_{\T}$. Define $h(y) = \inf\{ x\ge 0 \,:\, \mu([0, x]) \ge y/(2\pi) \}$, so that the pushforward of $\lambda_{\T}$ by $h$ is $\mu$, i.e., $\lambda_{\T} \circ h^{-1} = \mu$. If the target is $\mu = \mu_{\eta}$, we write $h_{\eta}$ for~$h$. The map $T_{\eta}(x,y) = (x+ h_{\eta}(y)/(2\pi) \bmod 1,y)$ preserves $\lambda_{[0,1]} \otimes \lambda_{\T}$, since each fibre $[0,1) \times \{y\}$ is mapped to itself by being merely rotated by~$h_{\eta}(y)/(2\pi)$. As above,
\[
\inpr{\K_{\eta}^k f}{f} = \int_{\T} e^{i k h_{\eta}(y)}\,d\lambda_{\T}(y) = \int_{\T} e^{i k y}\,d\mu_{\eta}(y) = \widehat{\mu}_{\eta}(-k),
\]
yielding~$\smash{ \mu^{\eta}_f } = \mu_{\eta}$, as desired. 
For the target $\lambda_{\T}$ we get $h(y)=y$,
so $T_0(x,y)=(x+y/(2\pi) \bmod 1,\ y)$ satisfies~$\smash{ \mu^0_f=\lambda_{\T} }$. By \Cref{thm:lowerW1bound} and
its proof (where $|\smash{ \widehat\lambda_{\T}(1)-\widehat\mu_\eta(1)}|=\eta$), we obtain
$d_*(\smash{ \mu^0_f,\mu^\eta_f})=\eta$ and $W_1(\smash{ \mu^0_f,\mu^\eta_f})\ge c\,\eta^{2/3}$ for the same
observable on the same space.

A classical construction for mpts with a prescribed spectral measure is by \emph{Gaussian dynamical systems} (cf.~\cite[Section 6.4]{KatokThouvenot} and also \cite[Definition~4.9]{el2010approximate}, \cite[Chapters~8 and~14]{cornfeld1982ergodic}), using shifts. The present construction is reminiscent of one presented in the context of signal processing, see~\cite{kay2010representation,baxevani2021signals}.

\section{Conclusion}

We have shown that for probability measures on the circle the inequality $d_*(\mu,\nu) \le W_1(\mu,\nu) \le C\,d_*(\mu,\nu)^{2/3}$ holds between the Wasserstein-1 and the Fourier-based distances, where the constant 1 and the exponent $2/3$ in these inequalities are sharp for vanishing distances of general probability measures.
Simple circle rotations and observables can be constructed, such that the $W_1$ distance and the difference of the Fourier coefficients of the associated spectral measures decay differently. 
A skew-product construction yields that the exponent $2/3$ can be realized by spectral measures of measure-preserving transformations.

\section*{Acknowledgements}

The authors would like to thank the Isaac Newton Institute for Mathematical Sciences, Cambridge, for support and hospitality during the programme \emph{Operator approaches to dynamics: new connections} where work on this paper was undertaken. This work was supported by EPSRC grant no EP/Z000580/1.

\section*{Statement on the use of AI}

The LLMs Claude Opus 5.5 (Anthropic) and GPT-6 Astra (OpenAI) have been used 
to check the manuscript for mathematical and grammatical correctness, 
and to identify additional relevant references.
During this process, the example in \Cref{ssec:realizing the gap} 
was proposed by these tools.
The authors take full responsibility for the contents of the manuscript.

\appendix
\section{Discrepancy Theory Background}
\label{app:weighted}

Here we shall summarize some results from~\cite{KN}.

\begin{defn}\label{def:discrepancy}
For a set $X = \{x_1, \dots, x_N\} \subset [0,1)$, the {discrepancy} $D_N(X)$ and {star discrepancy} $D_N^*(X)$ are defined as
\[
    D_N(X) = \sup_{0 \leq a \leq b < 1} \left| \frac{A([a, b); X)}{N} - (b-a) \right|,   \qquad
    D_N^*(X) = \sup_{z \in [0,1)} \left| \frac{A([0, z); X)}{N} - z \right|,
\]
where $A([a,b); X) = \sum_{k=1}^N \mathbf{1}_{[a, b)}(x_k)$. 
\end{defn}

\begin{remark}
It is well known that $D_N^*(X) \leq D_N(X) \leq 2 D_N^*(X)$.
\end{remark}

\begin{theorem}[\cite{KN}] \label{thm:logbound}
Let $\alpha \in \R\setminus \Q$ be badly approximable. 
For $k \in \N$, let $X_k = \{ \{j \alpha \}: j = 1, \ldots, k\}$. 
Then there exists a $C > 0$ such that for every $k$ we have
\[
k D_k(X_k) \leq C (1 + \log k).
\]
Moreover, denoting $\alpha_n = p_n / q_n$ the $n$-th convergent of $\alpha$, the same bound applies for $X^n_k = \{ \{j\alpha_n\}:j=1,\ldots,k\}$, for all $k = 1, \ldots, q_n$, with the constant $C$ not depending on $n$.
\end{theorem}

\begin{remark}
The first part of the theorem is a straightforward adaptation of \cite[p.~125, Theorem~3.4]{KN}, noting that the badly approximable property implies bounded partial quotients.
The extension for $\alpha_n$ follows from the proof of this theorem, 
observing that the proof of the bound 
up to $k = q_n$ only makes use of the continued fraction representation 
of $\alpha$ up to a denominator of $q_n$. 
Since the continued fraction representations of 
$\alpha$ and $\alpha_n$ coincide up to the denominator $q_n$, the same bound applies to both equally for $k \leq q_n$.
\end{remark}

\bibliographystyle{myalpha}
\bibliography{references}

@article{Rudin,
  title={Some theorems on {F}ourier coefficients},
  author={W.~Rudin},
  journal={Proc.\ Amer.\ Math.\ Soc.},
  volume={10},
  pages={855--859},
  year={1959}
}

@article{Shapiro,
  title={Extremal Problems for Polynomials and Power Series},
  author={H.S.~Shapiro},
  journal={Master's thesis, MIT},
  year={1951}
}

@book{Zyg,
  author    = {Antoni Zygmund},
  title     = {Trigonometric Series},
  volume    = {I},
  edition   = {3rd},
  publisher = {Cambridge University Press},
  year      = {2002},
  isbn      = {978-0521890533}
}

@book{KN,
  author    = {Lauwerens Kuipers and Harald Niederreiter},
  title     = {Uniform Distribution of Sequences},
  publisher = {Courier Corporation},
  year      = {2012},
  note      = {Reprint of the 1974 edition published by John Wiley \& Sons}
}

@book{Wal00,
  title={An introduction to ergodic theory},
  author={Walters, Peter},
  volume={79},
  year={1982},
  publisher={Springer Science \& Business Media}
}

@book{halmos1956lectures,
  title={Lectures on Ergodic Theory},
  author={Halmos, Paul Richard},
  volume={142},
  year={1956},
  publisher={American Mathematical Soc.}
}

@book{EFHN15,
  title={Operator theoretic aspects of ergodic theory},
  author={Eisner, Tanja and Farkas, B{\'a}lint and Haase, Markus and Nagel, Rainer},
  volume={272},
  year={2015},
  publisher={Springer}
}

@book{Nad20,
  title={Spectral Theory of Dynamical Systems},
  author={Nadkarni, Mahendra},
  edition={2nd},
  year={2020},
  publisher={Springer Singapore},
  DOI = {10.1007/978-981-15-6225-9}
}

@inproceedings{KatokThouvenot,
  title={Spectral properties and combinatorial constructions in ergodic theory},
  author={Katok, Anatole and Thouvenot, Jean-Paul},
  booktitle={Handbook of dynamical systems},
  volume={1(part 2)},
  pages={649--743},
  year={2006}
}

@article{korda2020data,
  title={Data-driven spectral analysis of the {K}oopman operator},
  author={Korda, Milan and Putinar, Mihai and Mezi{\'c}, Igor},
  journal={Applied and Computational Harmonic Analysis},
  volume={48},
  number={2},
  pages={599--629},
  year={2020},
  publisher={Elsevier}
}

@article{koopman1931hamiltonian,
  title={Hamiltonian systems and transformation in {H}ilbert space},
  author={Koopman, Bernard O},
  journal={Proceedings of the National Academy of Sciences},
  volume={17},
  number={5},
  pages={315--318},
  year={1931},
  publisher={National Acad Sciences}
}

@article{koopman1932dynamical,
  title={Dynamical systems of continuous spectra},
  author={Koopman, Bernard O and von Neumann, John},
  journal={Proceedings of the National Academy of Sciences},
  volume={18},
  number={3},
  pages={255--263},
  year={1932},
  publisher={National Acad Sciences}
}

@article{colbrook2021rigorous,
  title={Rigorous data-driven computation of spectral properties of {K}oopman operators for dynamical systems},
  author={Colbrook, Matthew J and Townsend, Alex},
  journal={Communications on Pure and Applied Mathematics},
  volume={77},
  number={1},
  pages={221--283},
  year={2024},
  publisher={Wiley Online Library}
}

@article{colbrook2023mpedmd,
  title={The {mpEDMD} algorithm for data-driven computations of measure-preserving dynamical systems},
  author={Colbrook, Matthew J},
  journal={SIAM Journal on Numerical Analysis},
  volume={61},
  number={3},
  pages={1585--1608},
  year={2023},
  publisher={SIAM}
}

@article{giannakis2024consistent,
  title={Consistent spectral approximation of Koopman operators using resolvent compactification},
  author={Giannakis, Dimitrios and Valva, Claire},
  journal={Nonlinearity},
  volume={37},
  number={7},
  pages={075021},
  year={2024},
  publisher={IOP Publishing}
}

@article{KoKu24,
	author = {Koltai, P{\'e}ter and Kunde, Philipp},
	doi = {10.1007/s00220-024-05004-8},
	journal = {Communications in Mathematical Physics},
	number = {5},
	pages = {120},
	title = {A {K}oopman--{T}akens Theorem: Linear Least Squares Prediction of Nonlinear Time Series},
	volume = {405},
	year = {2024}
}

@book{lasota2013chaos,
  title={Chaos, fractals, and noise: stochastic aspects of dynamics},
  author={Lasota, Andrzej and Mackey, Michael C},
  volume={97},
  year={2013},
  publisher={Springer Science \& Business Media}
}

@article{davies1982metastable1,
  title={Metastable states of symmetric {M}arkov semigroups {I}},
  author={Davies, Edward Brian},
  journal={Proceedings of the London Mathematical Society},
  volume={3},
  number={1},
  pages={133--150},
  year={1982},
  publisher={Oxford University Press}
}

@article{davies1982metastable2,
  title={Metastable states of symmetric {M}arkov semigroups {II}},
  author={Davies, Edward Brian},
  journal={Journal of the London Mathematical Society},
  volume={2},
  number={3},
  pages={541--556},
  year={1982},
  publisher={Wiley Online Library}
}

@book{boyarsky2012laws,
  title={Laws of chaos: invariant measures and dynamical systems in one dimension},
  author={Boyarsky, Abraham and Gora, Pawel},
  year={2012},
  publisher={Springer Science \& Business Media}
}

@article{dellnitz1999approximation,
  title={On the approximation of complicated dynamical behavior},
  author={Dellnitz, Michael and Junge, Oliver},
  journal={SIAM Journal on Numerical Analysis},
  volume={36},
  number={2},
  pages={491--515},
  year={1999},
  publisher={SIAM}
}

@article{froyland2013analytic,
  title={An analytic framework for identifying finite-time coherent sets in time-dependent dynamical systems},
  author={Froyland, Gary},
  journal={Physica D: Nonlinear Phenomena},
  volume={250},
  pages={1--19},
  year={2013},
  publisher={Elsevier}
}

@article{mauroy2012use,
  title={On the use of {F}ourier averages to compute the global isochrons of (quasi) periodic dynamics},
  author={Mauroy, Alexandre and Mezi{\'c}, Igor},
  journal={Chaos: An Interdisciplinary Journal of Nonlinear Science},
  volume={22},
  number={3},
  year={2012},
  publisher={AIP Publishing}
}

@book{schutte2013metastability,
  title={Metastability and {M}arkov state models in molecular dynamics},
  author={Sch{\"u}tte, Christof and Sarich, Marco},
  volume={24},
  year={2013},
  publisher={American Mathematical Soc.}
}

@book{engel2006short,
  title={A short course on operator semigroups},
  author={Engel, Klaus-Jochen and Nagel, Rainer},
  year={2006},
  publisher={Springer}
}

@article{Bobkov2016Proximity,
  author       = {Sergey G. Bobkov},
  title        = {Proximity of Probability Distributions in Terms of {F}ourier--{S}tieltjes Transforms},
  journal      = {Russian Mathematical Surveys},
  year         = {2016},
  volume       = {71},
  number       = {6},
  pages        = {1021--1079},
  doi          = {10.1070/RM9749}
}

@article{BobkovLedoux2021AKT,
  author       = {Sergey G. Bobkov and Michel Ledoux},
  title        = {A Simple {F}ourier Analytic Proof of the {AKT} Optimal Matching Theorem},
  journal      = {The Annals of Applied Probability},
  year         = {2021},
  volume       = {31},
  number       = {6},
  pages        = {2567--2584},
  doi          = {10.1214/20-AAP1656}
}

@article{Borda2021BerryEsseen,
  author       = {Bence Borda},
  title        = {{B}erry--{E}sseen Smoothing Inequality for the {W}asserstein Metric on Compact {L}ie Groups},
  journal      = {Journal of Fourier Analysis and Applications},
  year         = {2021},
  volume       = {27},
  pages        = {13},
  doi          = {10.1007/s00041-020-09803-0}
}

@article{borda2021equidistribution,
  title={Equidistribution of random walks on compact groups II. The {W}asserstein metric},
  author={Borda, Bence},
  journal={Bernoulli},
  volume={27},
  number={4},
  pages={2598--2623},
  year={2021},
  publisher={Bernoulli Society for Mathematical Statistics and Probability}
}

@article{borda2025smoothing,
  title={Smoothing inequalities for transport metrics in compact spaces},
  author={Borda, Bence and Cuenin, Jean-Claude},
  journal={arXiv preprint arXiv:2510.21380},
  year={2025}
}

@article{auricchio2020equivalence,
  title={The equivalence of {F}ourier-based and {W}asserstein metrics on imaging problems},
  author={Auricchio, Gennaro and Codegoni, Andrea and Gualandi, Stefano and Toscani, Giuseppe and Veneroni, Marco},
  journal={Rendiconti Lincei},
  volume={31},
  number={3},
  pages={627--649},
  year={2020}
}

@article{gabetta1995metrics,
  title={Metrics for Probability Distributions and the Trend to Equilibrium for Solutions of the {B}oltzmann Equation},
  author={Gabetta, Giuseppe and Toscani, Giuseppe and Wennberg, Bernt},
  journal={Journal of Statistical Physics},
  volume={81},
  number={5--6},
  pages={901--934},
  year={1995},
  doi={10.1007/BF02179298}
}

@article{toscani1999probability,
  title={Probability metrics and uniqueness of the solution to the {B}oltzmann equation for a {M}axwell gas},
  author={Toscani, Giuseppe and Villani, C{\'e}dric},
  journal={Journal of statistical physics},
  volume={94},
  number={3},
  pages={619--637},
  year={1999},
  publisher={Springer}
}

@article{mariucci2018wasserstein,
  title={Wasserstein and total variation distance between marginals of {L}{\'e}vy processes},
  author={Mariucci, Ester and Rei{\ss}, Markus},
  journal={Electronic Journal of Statistics},
  volume={12},
  number={2},
  year={2018},
  doi={10.1214/18-EJS1456},
  url={https://arxiv.org/abs/1710.02715}
}

@article{KantorovichRubinstein1958,
  author  = {Kantorovich, L. V. and Rubinstein, G. Sh.},
  title   = {On a Space of Completely Additive Functions},
  journal = {Vestnik Leningrad. Univ. Ser. Mat. Mekh. i Astron.},
  volume  = {13},
  number  = {7},
  pages   = {52--59},
  year    = {1958},
  note    = {In Russian}
}

@book{Villani2009OptimalTransport,
  author    = {Villani, C{\'e}dric},
  title     = {Optimal Transport: Old and New},
  series    = {Grundlehren der mathematischen Wissenschaften},
  volume    = {338},
  publisher = {Springer Berlin Heidelberg},
  year      = {2009},
  doi       = {10.1007/978-3-540-71050-9},
  isbn      = {978-3-540-71050-9}
}

@book{HornJohnson2012MatrixAnalysis,
  author    = {Horn, Roger A. and Johnson, Charles R.},
  title     = {Matrix Analysis},
  edition   = {2},
  publisher = {Cambridge University Press},
  year      = {2012},
  doi       = {10.1017/CBO9781139020411},
  isbn      = {978-0-521-54823-6}
}

@book{Conway1990FunctionalAnalysis,
  author    = {Conway, John B.},
  title     = {A Course in Functional Analysis},
  edition   = {2},
  series    = {Graduate Texts in Mathematics},
  volume    = {96},
  publisher = {Springer New York},
  year      = {1990},
  doi       = {10.1007/978-1-4757-4383-8}
}

@book{Petersen1983ErgodicTheory,
  author    = {Petersen, Karl E.},
  title     = {Ergodic Theory},
  publisher = {Cambridge University Press},
  year      = {1983},
  doi       = {10.1017/CBO9780511608728},
  isbn      = {978-0-521-38997-6}
}

@book{Arveson2002SpectralTheory,
  author    = {Arveson, William},
  title     = {A Short Course on Spectral Theory},
  series    = {Graduate Texts in Mathematics},
  volume    = {209},
  publisher = {Springer New York},
  year      = {2002},
  doi       = {10.1007/b97227},
  isbn      = {978-0-387-21518-1}
}

@book{ReedSimon1980FunctionalAnalysis,
  author    = {Reed, Michael and Simon, Barry},
  title     = {Methods of Modern Mathematical Physics. I: Functional Analysis},
  edition   = {Revised and enlarged},
  publisher = {Academic Press},
  address   = {New York},
  year      = {1980},
  isbn      = {978-0-12-585050-6}
}

@book{Takesaki1979OperatorAlgebrasI,
  author    = {Takesaki, Masamichi},
  title     = {Theory of Operator Algebras I},
  publisher = {Springer New York},
  year      = {1979},
  doi       = {10.1007/978-1-4612-6188-9},
  isbn      = {978-1-4612-6188-9}
}

@book{Levy1937TheorieAddition,
  author    = {L{\'e}vy, Paul},
  title     = {Th{\'e}orie de l'addition des variables al{\'e}atoires},
  publisher = {Gauthier-Villars},
  address   = {Paris},
  year      = {1937}
}

@book{Cramer1937RandomVariables,
  author    = {Cram{\'e}r, Harald},
  title     = {Random Variables and Probability Distributions},
  series    = {Cambridge Tracts in Mathematics and Mathematical Physics},
  volume    = {36},
  publisher = {Cambridge University Press},
  address   = {Cambridge},
  year      = {1937}
}

@book{baladi2000positive,
  title={Positive transfer operators and decay of correlations},
  author={Baladi, Viviane},
  volume={16},
  year={2000},
  publisher={World scientific}
}

@article{cao2024equivalence,
  title={On the equivalence between {F}ourier-based and {W}asserstein distances for probability measures on $\mathbb{N}$},
  author={Cao, Fei and Gong, Xiaoqian},
  journal={arXiv preprint arXiv:2404.04499},
  year={2024}
}

@article{ruzsa1994inequality,
  title={On an inequality of {E}rd{\H{o}}s and {T}ur{\'a}n concerning uniform distribution modulo one, {II}},
  author={Ruzsa, Imre Z},
  journal={Journal of Number Theory},
  volume={49},
  number={1},
  pages={84--88},
  year={1994},
  publisher={Elsevier}
}

@article{niederreiter1973berry,
  title={Berry--{E}sseen bounds and a theorem of {E}rd{\H o}s and {T}ur{\'a}n on uniform distribution mod 1},
  author={Niederreiter, Harald and Philipp, Walter},
  journal = {Duke Math. J.},
  volume = {40},
  pages = {633--649},
  year={1973},
  DOI = {10.1215/S0012-7094-73-04055-6}
}

@article{steinerberger2021wasserstein,
  title={Wasserstein distance, {F}ourier series and applications},
  author={Steinerberger, Stefan},
  journal={Monatshefte f{\"u}r Mathematik},
  volume={194},
  number={2},
  pages={305--338},
  year={2021},
  publisher={Springer}
}

@article{erdosturan1948a,
  title = {On a problem in the theory of uniform distribution, {I}},
  author = {Erd{\H o}s, P. and Tur{\'a}n, P.},
  journal = {Indag. Math.},
  volume = {10},
  pages = {370--378},
  year = {1948}
}

@article{erdosturan1948b,
  title = {On a problem in the theory of uniform distribution, {II}},
  author = {Erd{\H o}s, P. and Tur{\'a}n, P.},
  journal = {Indag. Math.},
  volume = {10},
  pages = {406--413},
  year = {1948}
}

@book{katznelson1968,
  title={An introduction to harmonic analysis},
  author={Katznelson, Yitzhak},
  year={1968},
  publisher={Wiley New York, London, Sydney, Toronto}
}

@article{cabrelli1995kantorovich,
  title={The {K}antorovich metric for probability measures on the circle},
  author={Cabrelli, Carlos A and Molter, Ursula M},
  journal={Journal of Computational and Applied Mathematics},
  volume={57},
  number={3},
  pages={345--361},
  year={1995},
  publisher={Elsevier}
}

@article{rabin2011transportation,
  title={Transportation distances on the circle},
  author={Rabin, Julien and Delon, Julie and Gousseau, Yann},
  journal={Journal of Mathematical Imaging and Vision},
  volume={41},
  number={1},
  pages={147--167},
  year={2011},
  publisher={Springer}
}

@article{baxevani2021signals,
  title={Signals Featuring Harmonics With Random Frequencies--Spectral, Distributional and Ergodic Properties},
  author={Baxevani, Anastassia and Podg{\'o}rski, Krzysztof},
  journal={IEEE Transactions on Signal Processing},
  volume={69},
  pages={2779--2794},
  year={2021},
  publisher={IEEE}
}

@article{kay2010representation,
  title={Representation and generation of non-{G}aussian wide-sense stationary random processes with arbitrary {PSD}s and a class of {PDF}s},
  author={Kay, Steven},
  journal={IEEE Transactions on Signal Processing},
  volume={58},
  number={7},
  pages={3448--3458},
  year={2010},
  publisher={IEEE}
}

@article{el2010approximate,
  title={Approximate transitivity property and {L}ebesgue spectrum},
  author={El Abdalaoui, El Houcein and Lema{\'n}czyk, M},
  journal={Monatshefte f{\"u}r Mathematik},
  volume={161},
  number={2},
  pages={121--144},
  year={2010},
  publisher={Springer}
}

@book{cornfeld1982ergodic,
  title={Ergodic theory},
  author={Cornfeld, Isaac P and Fomin, Sergei Vasilevich and Sinai, Yakov Grigor'evǐc},
  year={1982},
  publisher={Springer Science \& Business Media}
}

@article{karlsson2013uncertainty,
  title={Uncertainty bounds for spectral estimation},
  author={Karlsson, Johan and Georgiou, Tryphon T},
  journal={IEEE Transactions on Automatic Control},
  volume={58},
  number={7},
  pages={1659--1673},
  year={2013},
  publisher={IEEE}
}

@article{mohammadi2026toscani,
  title={{T}oscani--{F}ourier Distance on Probability Measures: {W}asserstein Control, Topological Equivalence on Model Classes, and Duality},
  author={Mohammadi, Mehrdad},
  journal={arXiv preprint arXiv:2609.23163},
  year={2026}
}

@article{krenedits2012three,
  title={Three-term idempotent counterexamples in the {H}ardy--{L}ittlewood majorant problem},
  author={Krenedits, S{\'a}ndor},
  journal={Journal of Mathematical Analysis and Applications},
  volume={388},
  number={1},
  pages={136--150},
  year={2012},
  publisher={Elsevier}
}

@article{hardylittlewood1935,
    author = {Hardy, G. H. and Littlewood, J. E.},
    title = {NOTES ON THE THEORY OF SERIES ({XIX}): A PROBLEM CONCERNING MAJORANTS OF {F}OURIER SERIES},
    journal = {The Quarterly Journal of Mathematics},
    volume = {os-6},
    number = {1},
    pages = {304-315},
    year = {1935},
    month = {01},
    issn = {0033-5606},
    doi = {10.1093/qmath/os-6.1.304},
}

@article{mcgehee1981,
 ISSN = {0003486X, 19398980},
 URL = {http://www.jstor.org/stable/2007000},
 author = {O. Carruth McGehee and Louis Pigno and Brent Smith},
 journal = {Annals of Mathematics},
 number = {3},
 pages = {613--618},
 publisher = {[Annals of Mathematics, Trustees of Princeton University on Behalf of the Annals of Mathematics, Mathematics Department, Princeton University]},
 title = {Hardy's Inequality and the {L1} norm of Exponential Sums},
 volume = {113},
 year = {1981}
}

@phdthesis{Mockenhaupt1996,
  author  = {Mockenhaupt, G.},
  title   = {Bounds in {Lebesgue} spaces of oscillatory integral operators},
  type    = {Habilitation thesis},
  school  = {Universit{\"a}t-Gesamthochschule Siegen, Fachbereich Mathematik},
  address = {Siegen},
  year    = {1996},
  note    = {52 pages}
}

@book{einsiedlerward2011,
  title={Ergodic Theory with a View Towards Number Theory},
  author={Manfred Einsiedler and Thomas Ward},
  series={Grad. Texts in Math.},
  volume={259},
  year={2011},
  publisher={Springer-Verlag London, Ltd., London}
}
\end{document}